\documentclass[11pt]{article}

\usepackage[english]{babel}
\usepackage[T1]{fontenc}
\usepackage[utf8]{inputenc}
\usepackage{lmodern}
\usepackage{microtype}
\usepackage{amsmath,amssymb,amsthm,mathtools}
\usepackage{mathrsfs}
\usepackage{geometry}
\usepackage[hidelinks]{hyperref}
\usepackage[nameinlink,capitalise,noabbrev]{cleveref}

\theoremstyle{plain}
\newtheorem{theorem}{Theorem}[section]
\newtheorem{proposition}[theorem]{Proposition}
\newtheorem{lemma}[theorem]{Lemma}
\newtheorem{corollary}[theorem]{Corollary}

\theoremstyle{definition}
\newtheorem{definition}[theorem]{Definition}

\theoremstyle{remark}
\newtheorem{remark}[theorem]{Remark}

\title{Pointwise Heat Square Functions: Spectral Filtering and Annular Stability}
\hypersetup{
    pdftitle={Pointwise Heat Square Functions: Spectral Filtering and Annular Stability},
    pdfauthor={Vicente Vergara},
    pdfkeywords={Heat equation, Littlewood--Paley g-function, Gamma multiplier, annular data, Riesz bounds}
}
\author{Vicente Vergara\footnote{Department of Mathematics, Faculty of Physical and Mathematical Sciences, University of Concepci\'on, Concepci\'on, Chile. \texttt{vvergaraa@udec.cl}}}
\date{}

\begin{document}

\maketitle

\begin{abstract}
We study the vertical Littlewood--Paley $g$-function of the heat
semigroup at the origin for radial initial data of the form
$u_0(x)=A(\log |x|^2)$. For data in the global Gaussian existence class,
the pointwise heat evolution reduces to a convolution in logarithmic
time. For Schwartz profiles, the square-function energy admits an exact
Fourier representation with multiplier
\[
    m_d(\xi)=|\xi|^2\frac{|\Gamma(d/2-i\xi)|^2}{\Gamma(d/2)^2}.
\]
The multiplier behaves as $|\xi|^2$ near zero and decays exponentially
at high logarithmic frequencies. Consequently, the square-function
seminorm is not equivalent to the homogeneous $\dot H^1$ seminorm.
For profiles constant on logarithmic intervals of fixed length $\ell>0$,
the conjunction of Gaussian admissibility and finiteness of the square
function is equivalent to square summability of the jumps between consecutive
intervals. The square-function energy is comparable to the squared
$\ell^2$ norm of the jumps, with constants depending only on $d$ and
$\ell$. Necessity follows from a distributional
rigidity lemma for the translates of the logarithmic kernel. As
$\ell\downarrow0$, the optimal lower constant is comparable to
$\ell^{-d}e^{-\pi^2/\ell}$, while the optimal upper constant is
asymptotic to $\ell^{-1}$. These estimates quantify the dependence of
annular stability on the logarithmic spacing.
\end{abstract}



\section{Introduction}
\label{sec:introduccion}

The smoothing effect of the heat equation does not by itself determine
how a solution varies in time at a fixed spatial point. For initial data
that need not decay at infinity, the spatial distribution of the datum
can give rise to persistent temporal oscillations, even for bounded
data; see \cite{VazquezZuazua2002}. Robinson and Rodr\'iguez-Bernal
\cite{RobinsonRodriguezBernal2018} identify Gaussian weighted classes
that are natural for existence of the heat-kernel solution. In particular,
their results on large-time behaviour relate pointwise observations to
the distribution of mass of the initial datum; their annular
constructions realize prescribed subsequential values at the origin
\cite[Section~6, Theorem~6.3 and Proposition~6.4]{RobinsonRodriguezBernal2018}.
The subsequent work \cite{RobinsonRodriguezBernal2020} develops the heat
semigroup on the corresponding Fr\'echet spaces, and
\cite{RobinsonRodriguezBernal2023} obtains further estimates for data
that are large at infinity, with applications to the Ornstein--Uhlenbeck
semigroup.

We study the relation between radial variations of the initial datum
and temporal variations of the solution at the origin, measured by
the classical vertical Littlewood--Paley $g$-function
\[
    g_\Delta(u_0)(0)^2
    =
    \int_0^\infty
    \left|t\partial_t e^{t\Delta}u_0(0)\right|^2
    \frac{\mathrm{d}t}{t},
\]
with the value $+\infty$ allowed. For the classical spatial
square-function estimates, see \cite{Stein1970,Stein1993,MartinezTorreaXu2006}.

\medskip
\noindent\emph{Logarithmic reduction and frequency filtering.}
For $d\geq1$, consider a locally integrable logarithmic profile
$A:\mathbb R\to\mathbb C$ and the associated radial datum
\begin{equation}
    u_0(x)=A(\log |x|^2),\qquad x\neq0,
    \label{eq:intro-log-profile}
\end{equation}
with arbitrary value at the origin. The variables $s=\log |x|^2$ and
$\tau=\log t$ express spatial and temporal dilations as translations.
The natural domain of this observation is the class
\[
    \mathscr G_d
    =
    \left\{A\in L^1_{\mathrm{loc}}(\mathbb R):
    \int_{\mathbb R}e^{-\varepsilon e^s}|A(s)|e^{ds/2}\,\mathrm{d}s
    <\infty\ \text{for every }\varepsilon>0\right\}.
\]
By Proposition~\ref{prop:log-radial-Gd-L01-equivalence},
this is exactly the logarithmic-radial realization of
$L^1_0(\mathbb R^d)$, the function-space version of the Gaussian existence
class in \cite{RobinsonRodriguezBernal2018,RobinsonRodriguezBernal2020}.

For $A\in\mathscr G_d$, Theorem~\ref{thm:logarithmic-convolution}
expresses the trace in logarithmic time as the convolution
\begin{equation}
    F(\tau):=e^{e^\tau\Delta}u_0(0)
    =T_dA(\tau)=(\check K_d*A)(\tau),
    \label{eq:intro-convolution}
\end{equation}
where $\check K_d(\sigma)=K_d(-\sigma)$ and
\[
    K_d(\sigma)=
    \frac{e^{d\sigma/2}e^{-e^\sigma/4}}{4^{d/2}\Gamma(d/2)}.
\]
This is a probability kernel. Its Fourier transform, with the
convention fixed in Section~\ref{sec:preliminares}, is
\begin{equation}
    \widehat K_d(\xi)=4^{-i\xi}
    \frac{\Gamma(d/2-i\xi)}{\Gamma(d/2)}.
    \label{eq:intro-gamma-transform}
\end{equation}
The transform calculation is an instance of classical Mellin analysis
\cite{SteinWeiss1971,Titchmarsh1948}. In fact, the change of variable
$r^2=y$ in the radial heat integral expresses the observation as a
normalized Laplace transform of $y^{d/2-1}A(\log y)$, evaluated at
$1/(4t)$. The severe instability of general Laplace inversion is well
known; see, for example, \cite{MarechalTrikiSimoTaoLee2024}. Our question
concerns instead the quadratic norm of the logarithmic time derivative
of this particular observation.

Since $t\partial_t=\partial_\tau$, we define the finite-energy class and the square-function seminorm by
\[
    \mathscr V_d=\{A\in\mathscr G_d:\partial_\tau T_dA\in L^2(\mathbb R)\},
\]
\begin{equation}
    \mathscr E_d(A)=\|\partial_\tau T_dA\|_{L^2(\mathbb R)},
    \label{eq:intro-visible-energy}
\end{equation}
where the seminorm is extended by $+\infty$ on
$\mathscr G_d\setminus\mathscr V_d$. The change of variables gives
$g_\Delta(u_0)(0)=\mathscr E_d(A)$ on $\mathscr G_d$
(Lemma~\ref{lem:temporal-visible-energy-identity}). For $A\in\mathcal S(\mathbb R)$,
Theorem~\ref{thm:temporal-square-gamma} gives
\begin{equation}
    g_\Delta(u_0)(0)^2=\mathscr E_d(A)^2
    =\frac1{2\pi}\int_{\mathbb R}m_d(\xi)|\widehat A(\xi)|^2\,\mathrm{d}\xi,
    \label{eq:intro-main-identity}
\end{equation}
with
\begin{equation}
    m_d(\xi)=|\xi|^2\frac{|\Gamma(d/2-i\xi)|^2}{\Gamma(d/2)^2}.
    \label{eq:intro-multiplier}
\end{equation}
By Proposition~\ref{prop:multiplier-regimes},
\[
    m_d(\xi)\sim |\xi|^2\quad(\xi\to0),
    \qquad
    m_d(\xi)\sim\frac{2\pi}{\Gamma(d/2)^2}
    |\xi|^{d+1}e^{-\pi|\xi|}\quad(|\xi|\to\infty).
\]
At low frequencies the multiplier has the same leading term as the
Fourier weight of the squared homogeneous $\dot H^1$ seminorm. At high logarithmic
frequencies, however, the Gaussian averaging introduces exponential
attenuation. Propositions~\ref{prop:low-frequency-limit} and
\ref{prop:high-frequency-limit} quantify these two regimes using slowly
varying profiles and frequency-localized oscillatory packets. In
particular, although $\mathscr E_d(A)\leq\|A'\|_{L^2}$, there is no
positive constant depending only on $d$ that gives the reverse
inequality throughout the Schwartz class.

\medskip
\noindent\emph{Stable control on a fixed annular geometry.}
A two-sided estimate holds when the profiles are restricted to a fixed
logarithmic lattice. Fix $\ell>0$ and consider a block-constant profile
\[
    A(s)=\sum_{k\in\mathbb Z}a_k\mathbf 1_{[k\ell,(k+1)\ell)}(s),
    \qquad h_k=a_k-a_{k-1}.
\]
The associated datum is constant on the annuli
$e^{k\ell/2}\leq |x|<e^{(k+1)\ell/2}$. Theorem~\ref{thm:discrete-annular-visibility-threshold}
shows that, for every such profile with complex levels,
\[
    A\in\mathscr V_d
    \quad\Longleftrightarrow\quad
    (h_k)_{k\in\mathbb Z}\in\ell^2(\mathbb Z).
\]
Square summability ensures Gaussian admissibility by the estimate
$|a_k|\leq |a_0|+\sqrt{|k|}\,\|h\|_{\ell^2}$. Whenever these conditions hold,
\[
    c_{d,\ell}\sum_{k\in\mathbb Z}|h_k|^2
    \leq \mathscr E_d(A)^2
    \leq C_{d,\ell}\sum_{k\in\mathbb Z}|h_k|^2,
    \qquad 0<c_{d,\ell}\leq C_{d,\ell}<\infty.
\]
For two profiles in this finite-energy class on the same lattice, the
estimate applied to their difference gives two-sided control of the
$\ell^2$ distance between their jump sequences by the $L^2$ distance
between the logarithmic time derivatives of their traces. The jumps
determine each profile up to an additive constant.
The optimal constants in this estimate are determined by the extrema
of the periodized Gamma symbol. Proposition~\ref{prop:optimal-riesz-bounds}
shows that, as $\ell\downarrow0$,
\[
    c_{d,\ell}^{\mathrm{opt}}\asymp_d \ell^{-d}e^{-\pi^2/\ell},
    \qquad C_{d,\ell}^{\mathrm{opt}}\sim\ell^{-1}.
\]
In particular, stability is not uniform in the logarithmic resolution:
the optimal lower bound deteriorates exponentially as the blocks become
finer.

The proof combines a representation of the trace derivative with
Riesz stability and distributional rigidity. The derivative is
represented in distributions by a series of translates
$K_d(k\ell-\tau)$, with coefficients $h_k$; see
Lemma~\ref{lem:infinite-block-distributional-identity}. Their Gramian
is determined by the explicit autocorrelation
\[
    C_d(v)=\frac{\Gamma(d)}{2^d\Gamma(d/2)^2}
    \operatorname{sech}^d(v/2).
\]
The stability of these translates is an instance of the theory of
shift-invariant spaces \cite{RonShen1995,Christensen2016}; see also
\cite[Section~2 and Theorem~4.1]{UlanovskiiZlotnikov2025} for stability
on separated sets. With $x=e^{-\tau}/4$, the system corresponds to
normalized exponentials $e^{dk\ell/2}e^{-e^{k\ell}x}$ in
$L^2((0,\infty),x^{d-1}\,\mathrm{d}x)$, up to a common normalization
constant. The substitution $z=e^{-x}$ relates it to lacunary M\"untz
systems, whose norm equivalences, Hilbert-space structure and weighted
decoupling are studied in
\cite{GurariiMatsaev1966,GaillardLefevre2018,FricainLefevre2019,LatoccaMunnier2025}.
The periodized Gamma symbol yields the Riesz bounds and their optimal
constants directly.

Gaussian admissibility yields a distributional series for the trace
derivative. Lemma~\ref{lem:L2-rigidity-Kd-translates} shows that when
its limit belongs to $L^2$, the coefficients belong to $\ell^2$ and the
series converges strongly in $L^2$. The proof uses translations and
finite differences in the auxiliary weighted Hilbert space to regularize
both coefficient tails before applying the Riesz bounds. This supplies
the necessity in the fixed-step characterization.

The function spaces satisfy
$BV(\mathbb R)\subsetneq\mathscr V_d\subsetneq\mathscr G_d
\subsetneq L^1_{\mathrm{loc}}(\mathbb R)$, with the convention
for $BV$ fixed in Section~\ref{sec:preliminares}.
The trace derivative determines a Gaussian-admissible profile up to
an additive constant (Proposition~\ref{prop:visible-energy-nullspace}).
Both finite and infinite square-function energy occur on dense subsets
of $\mathscr G_d$, and infinite energy is generic in the sense of Baire
(Proposition~\ref{prop:generic-divergent-visible-energy}).

The manuscript is organized as follows. Sections~\ref{sec:preliminares}
and \ref{sec:perfiles-logaritmicos} introduce the Gaussian and finite-energy
classes and establish the logarithmic reduction.
Section~\ref{sec:square-gamma} proves the spectral identity and its
frequency consequences. Section~\ref{sec:visible-functional-structure}
computes the autocorrelation and establishes the bounded variation
criterion. Section~\ref{sec:annular-blocks-discrete-thresholds} treats
blocks and annular data, the distributional rigidity argument and the
fixed-step characterization. Appendix~\ref{sec:appendix-topology}
establishes the Fr\'echet structures of the logarithmic Gaussian class
and the finite-energy class with its graph topology.

\section{Preliminaries and conventions}
\label{sec:preliminares}

Throughout, $d\in\mathbb N$ with $d\geq1$ is fixed. Locally integrable
functions, in particular the elements of $\mathscr G_d$ and
$\mathscr V_d$, are identified up to equality almost everywhere. Implicit constants may depend
on $d$ and on auxiliary cutoff functions specified locally, but not on the
scale variables $s$, $\sigma$, $\tau$ or on the frequency $\xi$.

We use standard asymptotic notation. If $X$ and $Y$ are nonnegative
quantities, we write
\[
    X\lesssim_{\alpha}Y
\]
when there exists a constant $C_{\alpha}>0$, depending only on the
parameters indicated by $\alpha$, such that $X\leq C_{\alpha}Y$. We write
\[
    X\asymp_{\alpha}Y
\]
when both $X\lesssim_{\alpha}Y$ and $Y\lesssim_{\alpha}X$ hold. When no
parameters are indicated, the implicit constant may depend only on $d$ and
on auxiliary objects fixed locally.

We also use the usual Landau conventions: $R(\eta)=O(Q(\eta))$ in a given
regime means that $|R(\eta)|\leq C|Q(\eta)|$ in that regime, with an
admissible constant in the preceding sense. Finally,
\[
    X(\eta)\sim Y(\eta)
\]
means that $X(\eta)/Y(\eta)\to1$ in the indicated regime.

We use the Fourier convention
\begin{equation}
    \widehat f(\xi)=\int_{\mathbb{R}}f(s)e^{-is\xi}\,\mathrm{d}s,
    \label{eq:fourier-convention}
\end{equation}
with inversion
\[
    f(s)=\frac{1}{2\pi}\int_{\mathbb{R}}\widehat f(\xi)e^{is\xi}\,\mathrm{d}\xi
\]
for sufficiently regular functions. With this normalization, Plancherel's
identity, understood by extension in $L^2(\mathbb{R})$, takes the form
\begin{equation}
    \|f\|_{L^2(\mathbb{R})}^2
    =
    \frac{1}{2\pi}\|\widehat f\|_{L^2(\mathbb{R})}^2.
    \label{eq:plancherel}
\end{equation}

We shall also use the standard notation for the one-dimensional homogeneous
Sobolev space associated with the Fourier transform; see, for instance,
\cite{SteinWeiss1971,Stein1970}. For smooth rapidly decaying functions,
\[
    \|A\|_{\dot H^1(\mathbb R)}
    :=
    \|A'\|_{L^2(\mathbb R)}
    =
    \left(
        \frac1{2\pi}
        \int_{\mathbb R}|\xi|^2|\widehat A(\xi)|^2\,\mathrm{d}\xi
    \right)^{1/2}.
\]
\begin{definition}[Gaussian classes]
\label{def:gaussian-classes}
For $\varepsilon>0$, we write
\[
    L^1_\varepsilon(\mathbb{R}^d)
    =
    \left\{
        f\in L^1_{\mathrm{loc}}(\mathbb{R}^d):
        \int_{\mathbb{R}^d}e^{-\varepsilon |x|^2}|f(x)|\,\mathrm{d}x<\infty
    \right\}.
\]
The corresponding global class is
\[
    L^1_0(\mathbb{R}^d)
    =
    \bigcap_{\varepsilon>0}L^1_\varepsilon(\mathbb{R}^d).
\]
These are the function-space versions of the
Gaussian existence classes studied in
\cite{RobinsonRodriguezBernal2018}.
\end{definition}

The heat semigroup is normalized by
\begin{equation}
    e^{t\Delta}f(x)
    =
    (4\pi t)^{-d/2}
    \int_{\mathbb{R}^d}e^{-|x-y|^2/4t}f(y)\,\mathrm{d}y,
    \qquad t>0,
    \label{eq:heat-semigroup}
\end{equation}
whenever the integral is defined; see, for instance,
\cite{Davies1989,Evans2010}. In particular, if
$f\in L^1_0(\mathbb R^d)$, then the integral is well defined for every
$t>0$ and every $x\in\mathbb R^d$; see
\cite[Proposition~5.1]{RobinsonRodriguezBernal2018}.

\subsection{Logarithmic Gaussian and finite-energy classes}
\label{subsec:log-gaussian-visible}

For $\varepsilon>0$ define the weighted seminorm
\begin{equation}
    p_{d,\varepsilon}(A)
    =
    \int_{\mathbb{R}}
    e^{-\varepsilon e^s}|A(s)|e^{ds/2}\,\mathrm{d}s.
    \label{eq:log-gaussian-seminorm}
\end{equation}
The logarithmic Gaussian class is
\begin{equation}
    \mathscr G_d
    =
    \left\{
        A\in L^1_{\mathrm{loc}}(\mathbb{R}):
        p_{d,\varepsilon}(A)<\infty
        \text{ for every }\varepsilon>0
    \right\}.
    \label{eq:log-gaussian-class}
\end{equation}
Equipped with the family of seminorms $p_{d,\varepsilon}$,
$\varepsilon>0$, this class encodes exactly the weight that appears when
the Gaussian condition is written in the variable $s=\log |x|^2$.

When speaking of convergence in $\mathscr G_d$, we use the locally convex
topology generated by the seminorms
\[
    A\mapsto p_{d,1/n}(A),
    \qquad n\geq1.
\]
Its basic properties are collected in
Appendix~\ref{sec:appendix-topology}.

\begin{lemma}[Local Gaussian density]
\label{lem:log-gaussian-density}
Let $A\in\mathscr G_d$. Then there exists a sequence
$A_n\in C_c^\infty(\mathbb{R})$ such that
\[
    p_{d,\varepsilon}(A_n-A)\to0
    \qquad\text{for every }\varepsilon>0.
\]
\end{lemma}

\begin{proof}
Let $\chi_R\in C_c^\infty(\mathbb R)$ satisfy $0\leq\chi_R\leq1$,
$\chi_R=1$ on $[-R,R]$ and $\operatorname{supp}\chi_R\subset[-2R,2R]$.
By dominated convergence, $A_R:=\chi_RA\to A$ in every
$p_{d,\varepsilon}$. For fixed $R$, convolution with a standard
compactly supported mollifier $\rho_\delta$ gives
$\rho_\delta*A_R\to A_R$ in $L^1(\mathbb R)$ as $\delta\to0$
(see \cite{Evans2010}). The supports remain in a fixed compact set
for $0<\delta\leq1$, on which the Gaussian weights are bounded.
Thus the convergence also holds in each $p_{d,\varepsilon}$.

Choose $R_n$ and then $\delta_n$ so that
$p_{d,1/n}(\rho_{\delta_n}*A_{R_n}-A)<1/n$.
For any $\varepsilon>0$ and all sufficiently large $n$,
$p_{d,\varepsilon}\leq p_{d,1/n}$. The resulting sequence in
$C_c^\infty(\mathbb R)$ therefore has the required convergence.
\end{proof}

Define the logarithmic kernel by
\begin{equation}
    K_d(\sigma)
    =
    \frac{|\mathbb{S}^{d-1}|}{2(4\pi)^{d/2}}
    e^{d\sigma/2}e^{-e^\sigma/4}.
    \label{eq:logarithmic-kernel-prelim}
\end{equation}
We also define the reflected kernel
\[
    \check K_d(\sigma):=K_d(-\sigma).
\]
We use the standard convolution convention on $\mathbb R$,
\[
    (f*g)(\tau)
    :=
    \int_{\mathbb R}f(\tau-s)g(s)\,\mathrm{d}s.
\]
For $A\in\mathscr G_d$ we define
\begin{equation}
    T_dA(\tau)
    =
    \int_{\mathbb{R}}K_d(s-\tau)A(s)\,\mathrm{d}s
    =
    (\check K_d*A)(\tau).
    \label{eq:logarithmic-trace-operator}
\end{equation}
Equivalently, with the change of variables $s=\tau+\sigma$,
\[
    T_dA(\tau)
    =
    \int_{\mathbb{R}}K_d(\sigma)A(\tau+\sigma)\,\mathrm{d}\sigma.
\]

\begin{lemma}[Uniform domination of the kernel on compact sets]
\label{lem:kernel-compact-domination}
Let $I\subset\mathbb R$ be compact. For every $k\geq0$ there exist
constants $C_{k,I}>0$ and $\varepsilon_I>0$ such that
\begin{equation}
    \sup_{\tau\in I}|K_d^{(k)}(s-\tau)|
    \leq
    C_{k,I}e^{-\varepsilon_I e^s}e^{ds/2},
    \qquad s\in\mathbb R.
    \label{eq:kernel-compact-domination}
\end{equation}
\end{lemma}

\begin{proof}
Differentiating the formula for $K_d$ shows inductively that
$K_d^{(k)}(\sigma)=P_k(e^\sigma)K_d(\sigma)$, where $P_k$ is a
polynomial: indeed,
\[
    K_d'(\sigma)=\left(d/2-e^\sigma/4\right)K_d(\sigma).
\]
Choose $M_I>0$ with $|\tau|\leq M_I$ on $I$. For $\tau\in I$,
$e^{s-\tau}\geq e^{-M_I}e^s$ and $e^{d(s-\tau)/2}\leq
e^{dM_I/2}e^{ds/2}$. Consequently, for some integer $N_k\geq0$,
\[
    |K_d^{(k)}(s-\tau)|
    \leq C_{k,I}(1+e^{N_ks})e^{ds/2}
            \exp(-e^{-M_I}e^s/4).
\]
The polynomial factor is absorbed by half the last exponential,
yielding \eqref{eq:kernel-compact-domination} with
$\varepsilon_I=e^{-M_I}/8$ and a constant depending only on $d,k,I$.
\end{proof}

\begin{lemma}[Regularization of the logarithmic trace]
\label{lem:logarithmic-trace-regularization}
Let $A\in\mathscr G_d$. Then $T_dA$ is well defined and belongs to
$C^\infty(\mathbb R)$. Moreover, for every $k\ge0$,
\[
    \partial_\tau^k T_dA(\tau)
    =
    (-1)^k
    \int_{\mathbb R}K_d^{(k)}(s-\tau)A(s)\,\mathrm{d}s.
\]
The map $T_d:\mathscr G_d\to C^\infty_{\mathrm{loc}}(\mathbb R)$ is
continuous.
\end{lemma}

\begin{proof}
Fix a compact interval $I$ and a slightly larger compact interval $J$
containing $I$ in its interior. Lemma~\ref{lem:kernel-compact-domination}
provides an integrable majorant against $|A(s)|$ for each kernel derivative,
uniformly for $\tau\in J$. Dominated convergence, applied successively to
the difference quotients on $I$, proves the derivative formula at every
order, including continuity of the resulting integrals. In particular,
for each $k\geq0$,
\[
    \sup_{\tau\in I}|\partial_\tau^k T_d A(\tau)|
    \leq C_{k,I}p_{d,\varepsilon_I}(A).
\]
Here $\varepsilon_I>0$ and $C_{k,I}$ are as in
Lemma~\ref{lem:kernel-compact-domination}. Choosing $n$ with
$1/n\leq\varepsilon_I$ gives the corresponding estimate by
$p_{d,1/n}(A)$ and proves continuity in the stated topology.
\end{proof}

\begin{definition}[Finite-energy class]
\label{def:visible-class}
Define the finite-energy class by
\begin{equation}
    \mathscr V_d
    =
    \left\{
        A\in\mathscr G_d:
        \partial_\tau T_dA\in L^2(\mathbb R)
    \right\}.
    \label{eq:visible-class}
\end{equation}
For $A\in\mathscr G_d$ we define the extended square-function seminorm by
\begin{equation}
    \mathscr E_d(A)
    :=
    \begin{cases}
        \|\partial_\tau T_dA\|_{L^2(\mathbb R)},
            & A\in\mathscr V_d,\\[2mm]
        +\infty,
            & A\in\mathscr G_d\setminus\mathscr V_d.
    \end{cases}
    \label{eq:extended-visible-energy}
\end{equation}
We call $\mathscr E_d(A)^2$ the square-function energy.
\end{definition}

In what follows, $BV(\mathbb R)$ is understood in the sense of locally
integrable profiles whose distributional derivative is a finite Radon
measure on $\mathbb R$ (complex-valued for complex $A$). We use the
bounded representative associated with finite total variation; see
\cite{AmbrosioFuscoPallara2000} for the real-valued theory, applied to
the real and imaginary parts in the complex case. Thus, if $A\in BV(\mathbb R)$, then
\[
    |DA|(\mathbb R)<\infty
    \qquad\text{and}\qquad
    A\in L^\infty(\mathbb R).
\]

\begin{remark}[The square-function seminorm]
\label{rem:visible-energy-seminorm}
The class $\mathscr V_d$ is a vector space and $\mathscr E_d$ is a
seminorm on it, by linearity of $T_d$ and the triangle inequality in
$L^2$. Since the kernel has mass one, constants have seminorm zero.
Proposition~\ref{prop:visible-energy-nullspace} identifies the kernel
of this seminorm exactly.
\end{remark}

\begin{remark}[Schwartz profiles and Gaussian admissibility]
\label{rem:schwartz-scope}
Every Schwartz profile is bounded and belongs to $\mathscr G_d$.
Its associated radial datum belongs to $L^1_0(\mathbb R^d)$ by
Proposition~\ref{prop:log-profile-roro-class}. Spatial integrability
would additionally require $\int_{\mathbb R}|A(s)|e^{ds/2}\,\mathrm{d}s<\infty$.
\end{remark}

The elementary identity
\begin{equation}
    |\mathbb{S}^{d-1}|=\frac{2\pi^{d/2}}{\Gamma(d/2)}
    \label{eq:sphere-measure}
\end{equation}
will be used to normalize the logarithmic kernel.

\section{Logarithmic radial profiles}
\label{sec:perfiles-logaritmicos}

We identify the radial realization of the Gaussian existence class
and express the heat solution at the origin as a convolution in
logarithmic time. We then compute the Fourier transform of its kernel.

\subsection{The logarithmic Gaussian class}
\label{subsec:logarithmic-gaussian-structure}

Recall that $L^1_0(\mathbb R^d)$ denotes the class of locally integrable
data such that
\[
    \int_{\mathbb R^d}e^{-\varepsilon |x|^2}|u_0(x)|\,\mathrm{d}x
    <
    \infty
    \qquad\text{for every }\varepsilon>0.
\]
The class $\mathscr G_d$ is exactly the representation of this condition
inside the logarithmic-radial subclass.

\begin{proposition}[Logarithmic-radial Gaussian equivalence]
\label{prop:log-profile-roro-class}
\label{prop:log-radial-Gd-L01-equivalence}
Let $A\in L^1_{\mathrm{loc}}(\mathbb R)$ and define
\[
    u_0(x)=A(\log |x|^2),
    \qquad x\neq0,
\]
with arbitrary value at $x=0$. Then
\[
    u_0\in L^1_0(\mathbb R^d)
    \quad\Longleftrightarrow\quad
    A\in\mathscr G_d.
\]
More precisely, for every $\varepsilon>0$,
\begin{equation}
    \int_{\mathbb R^d}e^{-\varepsilon |x|^2}|u_0(x)|\,\mathrm{d}x
    =
    \frac{|\mathbb S^{d-1}|}{2}
    \int_{\mathbb R}e^{-\varepsilon e^s}|A(s)|e^{ds/2}\,\mathrm{d}s.
    \label{eq:gaussian-log-integral}
\end{equation}
\end{proposition}

\begin{proof}
The identity follows from polar coordinates and the change of variables
$s=\log r^2$:
\[
    r^{d-1}\,\mathrm{d}r
    =
    \frac12 e^{ds/2}\,\mathrm{d}s,
    \qquad
    e^{-\varepsilon r^2}=e^{-\varepsilon e^s}.
\]
Thus finiteness of the left-hand side for every $\varepsilon>0$ is
equivalent to finiteness of $p_{d,\varepsilon}(A)$ for every
$\varepsilon>0$, which is precisely the condition $A\in\mathscr G_d$.
\end{proof}

\begin{remark}[The logarithmic-radial image is strict]
\label{rem:log-radial-image-strict}
Proposition~\ref{prop:log-radial-Gd-L01-equivalence} characterizes
$L^1_0$ only inside the logarithmic-radial subclass. This subclass is
strict in $L^1_0(\mathbb R^d)$:
\[
    \{A(\log |x|^2):A\in\mathscr G_d\}
    \subsetneq
    L^1_0(\mathbb R^d).
\]
For example, $u_0(x)=e^{-|x|^2}(1+x_1)$ belongs to
$L^1_0(\mathbb R^d)$, but cannot be written as $A(\log |x|^2)$.
\end{remark}

We recall a Gaussian comparison in the variables $t$ and $\tau=\log t$.

\begin{lemma}[Logarithmic comparison of pointwise observations]
\label{lem:log-pointwise-observation-comparison}
Let $u_0\in L^1_0(\mathbb R^d)$, and let
\[
    u(x,t)=e^{t\Delta}u_0(x).
\]
Then, for every $a>1$, every $x\in\mathbb R^d$, and every $t>0$,
\[
    |u(x,t)|
    \le
    a^{d/2}
    \exp\!\left(\frac{|x|^2}{4(a-1)t}\right)
    e^{at\Delta}|u_0|(0).
\]
Equivalently, in logarithmic time $t=e^\tau$,
\[
    |u(x,e^\tau)|
    \le
    a^{d/2}
    \exp\!\left(\frac{|x|^2}{4(a-1)e^\tau}\right)
    e^{e^{\tau+\log a}\Delta}|u_0|(0).
\]
In particular, for every $R>0$, $\tau_0\in\mathbb R$, and $a>1$,
\[
    \sup_{|x|\le R}|u(x,e^\tau)|
    \le
    C_{d,a,R,\tau_0}
    e^{e^{\tau+\log a}\Delta}|u_0|(0),
    \qquad \tau\ge\tau_0,
\]
where
\[
    C_{d,a,R,\tau_0}
    =
    a^{d/2}
    \exp\!\left(\frac{R^2}{4(a-1)e^{\tau_0}}\right).
\]
\end{lemma}

\begin{proof}
The comparison is the one used in
\cite[Lemma~3.1]{RobinsonRodriguezBernal2018}. For $0<\delta<1$,
Young's inequality gives
\[
    |x-y|^2\geq(1-\delta)|y|^2+(1-\delta^{-1})|x|^2.
\]
Taking $\delta=1-1/a$ gives
\[
    e^{-|x-y|^2/(4t)}
    \leq e^{|x|^2/(4(a-1)t)}e^{-|y|^2/(4at)}.
\]
Integrating against $|u_0(y)|$ and inserting the heat-kernel
normalization proves the first estimate. The second follows by
$t=e^\tau$, and the last by $|x|\leq R$ and $\tau\geq\tau_0$.
\end{proof}

\begin{remark}[Observation at the origin]
\label{rem:origin-as-canonical-observation-point}
Lemma~\ref{lem:log-pointwise-observation-comparison} bounds the heat
solution at $x$ by the heat evolution of $|u_0|$ at the origin at a
dilated time. At the origin, radial symmetry yields the convolution
in logarithmic time established in
Theorem~\ref{thm:logarithmic-convolution}.
\end{remark}

\begin{theorem}[Logarithmic convolution of the pointwise heat solution]
\label{thm:logarithmic-convolution}
Let $A\in\mathscr G_d$ and define
\begin{equation}
    u_0(x)=A(\log |x|^2),
    \qquad x\neq0,
    \label{eq:log-profile-definition}
\end{equation}
with arbitrary value at $x=0$. Define
\begin{equation}
    F(\tau)=e^{e^\tau\Delta}u_0(0),
    \qquad \tau\in\mathbb{R}.
    \label{eq:heat-trace-F}
\end{equation}
Then
\begin{equation}
    F(\tau)
    =
    \int_{\mathbb R}K_d(\sigma)A(\tau+\sigma)\,\mathrm{d}\sigma
    =
    T_dA(\tau)
    =
    (\check K_d*A)(\tau),
    \label{eq:log-convolution-formula}
\end{equation}
where $K_d$ is the logarithmic kernel defined in
\eqref{eq:logarithmic-kernel-prelim}. Moreover,
$K_d(\sigma)>0$ for every $\sigma\in\mathbb R$ and
\begin{equation}
    \int_{\mathbb R}K_d(\sigma)\,\mathrm{d}\sigma=1.
    \label{eq:kernel-mass-one}
\end{equation}
\end{theorem}

\begin{proof}
By Proposition~\ref{prop:log-radial-Gd-L01-equivalence}, the heat
integral is absolutely convergent. In polar coordinates,
\[
    F(\tau)=(4\pi e^\tau)^{-d/2}|\mathbb S^{d-1}|
    \int_0^\infty e^{-r^2/(4e^\tau)}A(\log r^2)r^{d-1}\,\mathrm{d}r.
\]
The substitution $r^2=e^{\tau+\sigma}$ gives
$r^{d-1}\,\mathrm{d}r=\tfrac12 e^{d(\tau+\sigma)/2}\,\mathrm{d}\sigma$.
Thus $F(\tau)=\int_{\mathbb R}K_d(\sigma)A(\tau+\sigma)\,\mathrm{d}\sigma$,
which is \eqref{eq:log-convolution-formula} by
\eqref{eq:logarithmic-trace-operator}. Positivity follows from the
formula for $K_d$. For the mass, set $z=e^\sigma/4$ and use
\eqref{eq:sphere-measure} to obtain
\[
    \int_{\mathbb R} K_d(\sigma)\,\mathrm{d}\sigma
    =\frac{1}{\Gamma(d/2)}\int_0^\infty z^{d/2-1}e^{-z}\,\mathrm{d}z=1.
\]
\end{proof}

\begin{remark}[Annular formulation of the Gaussian condition]
\label{rem:annular-reading}
The identity \eqref{eq:gaussian-log-integral} expresses Gaussian
admissibility in logarithmic coordinates. If $A$ is constant on
intervals $I_k$, the radial datum is constant on the annuli
$\{x\in\mathbb R^d:\log |x|^2\in I_k\}$, as in the annular framework of
\cite{RobinsonRodriguezBernal2018}.
\end{remark}

\begin{proposition}[Gamma transform of the kernel]
\label{prop:gamma-transform-kernel}
With the convention \eqref{eq:fourier-convention}, the kernel $K_d$
satisfies
\begin{equation}
    \widehat K_d(\xi)=
    4^{-i\xi}\frac{\Gamma(d/2-i\xi)}{\Gamma(d/2)}.
    \label{eq:gamma-transform-kernel}
\end{equation}
In particular,
\begin{equation}
    |\widehat K_d(\xi)|^2=
    \frac{|\Gamma(d/2-i\xi)|^2}{\Gamma(d/2)^2}.
    \label{eq:gamma-transform-modulus}
\end{equation}
\end{proposition}

\begin{proof}
Using \eqref{eq:logarithmic-kernel-prelim} and
\eqref{eq:sphere-measure}, the substitution $z=e^\sigma/4$ gives
\[
    \widehat K_d(\xi)
    =\frac{4^{-i\xi}}{\Gamma(d/2)}
      \int_0^\infty z^{d/2-i\xi-1}e^{-z}\,\mathrm{d}z.
\]
Euler's integral for the Gamma function gives
\eqref{eq:gamma-transform-kernel}; taking absolute values yields
\eqref{eq:gamma-transform-modulus}.
\end{proof}

\begin{proposition}[Kernel of the square-function seminorm]
\label{prop:visible-energy-nullspace}
If $A\in\mathscr G_d$, then $\mathscr E_d(A)=0$ if and only if $A$ is
constant almost everywhere. Consequently $\mathscr E_d$ is a norm on
$\mathscr V_d/\mathbb C$, where $\mathbb C$ denotes the constant profiles.
\end{proposition}

\begin{proof}
If $\mathscr E_d(A)=0$, the smoothness of the trace implies that
$T_dA\equiv c$ for some $c\in\mathbb C$. Since the kernel has mass one,
$T_d(A-c)=0$. With $y=e^s$, the convolution formula gives
\[
    \int_0^\infty e^{-zy}y^{d/2-1}(A(\log y)-c)\,\mathrm{d}y=0,
    \qquad z>0.
\]
Write $f(y)=y^{d/2-1}(A(\log y)-c)$ for $y>0$. Gaussian admissibility
ensures $e^{-ay}f(y)\in L^1(0,\infty)$ for each $a>0$. The integral
$L(z)=\int_0^\infty e^{-zy}f(y)\,\mathrm{d}y$ defines a holomorphic
function on $\operatorname{Re}z>0$: on each compact subset of this
half-plane the differentiated integrands are dominated by a constant
multiple of $e^{-ay}|f(y)|$ for some $a>0$. The identity theorem gives
$L(z)=0$ throughout the half-plane. For each $a>0$, the Fourier transform
of the zero extension of $e^{-ay}f(y)$ is therefore $L(a+i\xi)=0$ for
all $\xi\in\mathbb R$. Fourier uniqueness in $L^1$ yields $f=0$ almost
everywhere, and hence $A=c$ almost everywhere. The reverse implication
follows from the mass-one normalization. The quotient norm assertion
follows from the seminorm property.
\end{proof}

\section{Temporal square function and Gamma multiplier}
\label{sec:square-gamma}

We derive the Fourier representation of the square-function energy
and its low- and high-frequency asymptotics.

For an initial datum $u_0$ for which the heat evolution is defined and
differentiable in time at $x$, the vertical Littlewood--Paley $g$-function
associated with the heat semigroup is
\[
    g_\Delta(u_0)(x)
    =
    \left(
        \int_0^\infty
        \left|t\,\partial_t(e^{t\Delta}u_0)(x)\right|^2
        \frac{\mathrm{d}t}{t}
    \right)^{1/2},
\]
with the value $+\infty$ allowed; see
\cite{Stein1970,Stein1993,MartinezTorreaXu2006}.
Throughout this work we consider only its value at the origin:
\begin{equation}
    g_\Delta(u_0)(0)^2
    =
    \int_0^\infty
    \left|
        t\,\partial_t e^{t\Delta}u_0(0)
    \right|^2
    \frac{\mathrm{d}t}{t}.
    \label{eq:temporal-square-definition}
\end{equation}

\begin{lemma}[Logarithmic-time identity for the square function]
\label{lem:temporal-visible-energy-identity}
Let $A\in\mathscr G_d$ and $u_0(x)=A(\log |x|^2)$ for $x\neq0$, with
arbitrary value at the origin. Then, as an identity in $[0,+\infty]$,
\begin{equation}
    g_\Delta(u_0)(0)^2
    =\int_{\mathbb R}|\partial_\tau T_dA(\tau)|^2\,\mathrm{d}\tau
    =\mathscr E_d(A)^2.
    \label{eq:square-as-Fprime}
\end{equation}
In particular, $A\in\mathscr V_d$ if and only if $g_\Delta(u_0)(0)<\infty$.
\end{lemma}

\begin{proof}
Theorem~\ref{thm:logarithmic-convolution} and
Lemma~\ref{lem:logarithmic-trace-regularization} give the smooth trace
$F(\tau)=e^{e^\tau\Delta}u_0(0)=T_dA(\tau)$. With $t=e^\tau$, the
classical chain rule yields $t\partial_t(e^{t\Delta}u_0)(0)=F'(\tau)$.
The change of variables $\mathrm{d}t/t=\mathrm{d}\tau$ in the nonnegative
integral \eqref{eq:temporal-square-definition} gives the asserted identity,
including the case of divergence.
\end{proof}

\begin{theorem}[Temporal square function and Gamma multiplier]
\label{thm:temporal-square-gamma}
Let $A\in\mathcal S(\mathbb R)$ and let
\[
    u_0(x)=A(\log |x|^2)
\]
for $x\neq0$, with arbitrary value at $x=0$. Then
$A\in\mathscr V_d$ and
\begin{equation}
    g_\Delta(u_0)(0)^2
    =
    \mathscr E_d(A)^2
    =
    \frac1{2\pi}
    \int_{\mathbb R}
    m_d(\xi)|\widehat A(\xi)|^2\,\mathrm{d}\xi,
    \label{eq:temporal-square-gamma-identity}
\end{equation}
where
\begin{equation}
    m_d(\xi)
    =
    |\xi|^2
    \frac{|\Gamma(d/2-i\xi)|^2}{\Gamma(d/2)^2}.
    \label{eq:gamma-multiplier-md}
\end{equation}
\end{theorem}

\begin{proof}
Since $A\in\mathcal S(\mathbb R)\subset\mathscr G_d$, the trace is
$F=\check K_d*A$ by Theorem~\ref{thm:logarithmic-convolution}.
The difference quotients of $A$ are bounded by $\|A'\|_\infty$;
since $K_d\in L^1$, dominated convergence gives
\begin{equation}
    F'(\tau)=\int_{\mathbb R}K_d(\sigma)A'(\tau+\sigma)\,\mathrm{d}\sigma.
    \label{eq:Fprime-log-convolution}
\end{equation}
Young's inequality and the mass-one normalization imply
$\|F'\|_2\leq\|A'\|_2$, so $A\in\mathscr V_d$.
The Fourier convolution formula gives
$\widehat{F'}(\xi)=i\xi\widehat K_d(-\xi)\widehat A(\xi)$.
Plancherel's identity and Lemma~\ref{lem:temporal-visible-energy-identity}
therefore yield
\[
    g_\Delta(u_0)(0)^2=\mathscr E_d(A)^2
    =\frac1{2\pi}\int_{\mathbb R}|\xi|^2
    |\widehat K_d(-\xi)|^2|\widehat A(\xi)|^2\,\mathrm{d}\xi.
\]
Since $K_d$ is real, $|\widehat K_d(-\xi)|=|\widehat K_d(\xi)|$.
Substitution of \eqref{eq:gamma-transform-modulus} completes the proof.
\end{proof}

\begin{proposition}[Multiplier regimes]
\label{prop:multiplier-regimes}
The multiplier $m_d$ defined in \eqref{eq:gamma-multiplier-md} satisfies
\begin{equation}
    m_d(\xi)=\xi^2+O(\xi^4),
    \qquad \xi\to0,
    \label{eq:md-low-frequency}
\end{equation}
and
\begin{equation}
    m_d(\xi)
    \sim
    \frac{2\pi}{\Gamma(d/2)^2}
    |\xi|^{d+1}e^{-\pi|\xi|},
    \qquad |\xi|\to\infty.
    \label{eq:md-high-frequency}
\end{equation}
\end{proposition}

\begin{proof}
For the low-frequency regime we use that the function
\[
    \xi\mapsto
    \frac{|\Gamma(d/2-i\xi)|^2}{\Gamma(d/2)^2}
\]
is smooth, even, and equal to $1$ at $\xi=0$. Therefore
\[
    \frac{|\Gamma(d/2-i\xi)|^2}{\Gamma(d/2)^2}
    =
    1+O(\xi^2),
    \qquad \xi\to0.
\]
Multiplying by $|\xi|^2$ gives
\eqref{eq:md-low-frequency}.

For the high-frequency regime we use Stirling's formula in vertical strips
for the Gamma function \cite{Olver1997,WhittakerWatson1996}:
\[
    |\Gamma(a+i\xi)|^2
    \sim
    2\pi |\xi|^{2a-1}e^{-\pi|\xi|},
    \qquad |\xi|\to\infty,
\]
with $a=d/2$. Then
\[
    |\Gamma(d/2-i\xi)|^2
    \sim
    2\pi |\xi|^{d-1}e^{-\pi|\xi|}.
\]
Multiplying by $|\xi|^2/\Gamma(d/2)^2$ gives
\eqref{eq:md-high-frequency}.
\end{proof}

\begin{corollary}[Comparison with \texorpdfstring{$\dot H^1$}{Hdot1}]
\label{cor:comparison-hdot-one}
For every $A\in\mathcal S(\mathbb R)$,
\begin{equation}
    \mathscr E_d(A)
    \leq
    \|A'\|_{L^2(\mathbb R)}.
    \label{eq:comparison-hdot-one}
\end{equation}
\end{corollary}

\begin{proof}
The mass-one normalization gives $|\widehat K_d(\xi)|\leq1$,
so $m_d(\xi)\leq |\xi|^2$. The assertion follows from
\eqref{eq:temporal-square-gamma-identity} and Plancherel's identity.
\end{proof}

\begin{remark}[Frequency dependence of the square-function seminorm]
\label{rem:visible-energy-scope}
The multiplier in \eqref{eq:temporal-square-gamma-identity} has the
behavior of a first-order homogeneous Sobolev seminorm near zero
frequency and decays exponentially at high frequencies. The following
scaling limits quantify these two regimes.
\end{remark}

\subsection{Spectral contrasts in the smooth class}
\label{subsec:smooth-spectral-contrasts}

We quantify the two frequency regimes using dilated profiles and
frequency-localized oscillatory packets.

\subsubsection{Low logarithmic frequency profiles}
\label{subsec:baja-frecuencia-logaritmica}

\begin{proposition}[Low-frequency limit]
\label{prop:low-frequency-limit}
Let $\phi\in\mathcal S(\mathbb R)$ and, for $L\geq1$, define
\[
    A_L(s)=\phi(s/L).
\]
Let also
\[
    u_{0,L}(x)=A_L(\log |x|^2),
    \qquad x\neq0,
\]
with arbitrary value at $x=0$. Then
\[
    L\,g_\Delta(u_{0,L})(0)^2
    =
    L\,\mathscr E_d(A_L)^2
    \longrightarrow
    \|\phi'\|_{L^2(\mathbb R)}^2
    \qquad (L\to\infty).
\]
If moreover $\phi\not\equiv0$, then
\[
    g_\Delta(u_{0,L})(0)^2
    =
    \mathscr E_d(A_L)^2
    \sim
    \|A_L'\|_{L^2(\mathbb R)}^2
    \qquad (L\to\infty).
\]
\end{proposition}

\begin{proof}
Since $\widehat{A_L}(\xi)=L\widehat\phi(L\xi)$,
Theorem~\ref{thm:temporal-square-gamma} gives
\[
    L\mathscr E_d(A_L)^2=\frac1{2\pi}\int_{\mathbb R}
    L^2m_d(\eta/L)|\widehat\phi(\eta)|^2\,\mathrm{d}\eta.
\]
By \eqref{eq:md-low-frequency}, $L^2m_d(\eta/L)\to|\eta|^2$,
and $0\leq L^2m_d(\eta/L)\leq|\eta|^2$ by the multiplier bound
in the proof of Corollary~\ref{cor:comparison-hdot-one}.
Dominated convergence and Plancherel give the first limit.
Since $\|A_L'\|_2^2=L^{-1}\|\phi'\|_2^2$ and $\|\phi'\|_2>0$
when $\phi$ is nonzero, the asymptotic equivalence follows.
\end{proof}

The limit identifies the first-order homogeneous Sobolev seminorm in the low-frequency regime.

\subsubsection{High-frequency oscillatory packets}
\label{subsec:paquetes-alta-frecuencia}

The high-frequency asymptotics below require explicit localization in
frequency. Indeed, Stirling's
asymptotic formula for the Gamma multiplier produces the dominant decay
$e^{-\pi|\xi|}$ as $|\xi|\to\infty$, so frequency tails may affect the
principal term under large shifts.

\begin{proposition}[High-frequency limit]
\label{prop:high-frequency-limit}
Let $\phi\in\mathcal S(\mathbb R)$ be nonzero and assume that
$\widehat\phi\in C_c^\infty(\mathbb R)$. For $\lambda\geq1$, define
\[
    A_\lambda(s)=\phi(s)\cos(\lambda s).
\]
Let also
\[
    u_{0,\lambda}(x)=A_\lambda(\log |x|^2),
    \qquad x\neq0,
\]
with arbitrary value at $x=0$. Then
\[
    \lambda^{-(d+1)}e^{\pi\lambda}
    g_\Delta(u_{0,\lambda})(0)^2
    =
    \lambda^{-(d+1)}e^{\pi\lambda}
    \mathscr E_d(A_\lambda)^2
    \longrightarrow
    C_{d,\phi},
    \qquad \lambda\to\infty,
\]
where
\[
    C_{d,\phi}
    =
    \frac{1}{2\Gamma(d/2)^2}
    \int_{\mathbb R}
    \cosh(\pi\eta)|\widehat\phi(\eta)|^2\,\mathrm{d}\eta.
\]
In particular,
\[
    g_\Delta(u_{0,\lambda})(0)^2
    =
    \mathscr E_d(A_\lambda)^2
    \sim
    C_{d,\phi}\lambda^{d+1}e^{-\pi\lambda}
    \qquad (\lambda\to\infty).
\]
\end{proposition}

\begin{proof}
Choose $R>0$ with $\operatorname{supp}\widehat\phi\subset[-R,R]$.
The two summands of
$\widehat{A_\lambda}(\xi)=\tfrac12(\widehat\phi(\xi-\lambda)+
\widehat\phi(\xi+\lambda))$ have disjoint supports for $\lambda>R$.
Using the spectral identity and evenness of $m_d$ gives
\[
    \mathscr E_d(A_\lambda)^2=\frac1{8\pi}\int_{\mathbb R}
    [m_d(\lambda+\eta)+m_d(\lambda-\eta)]
    |\widehat\phi(\eta)|^2\,\mathrm{d}\eta.
\]
By \eqref{eq:md-high-frequency}, uniformly for $|\eta|\leq R$,
\[
    \frac{m_d(\lambda\pm\eta)}{\lambda^{d+1}e^{-\pi\lambda}}
    \longrightarrow \frac{2\pi}{\Gamma(d/2)^2}e^{\mp\pi\eta}.
\]
Passing to the limit in the integral yields $C_{d,\phi}$,
which is strictly positive since $\phi$ is nonzero.
\end{proof}

For the same packets, Plancherel's identity and the disjointness of the
frequency supports for large $\lambda$ give
\[
    \|A_\lambda'\|_{L^2(\mathbb R)}^2
    \sim \frac{\lambda^2}{2}\|\phi\|_{L^2(\mathbb R)}^2
    \qquad(\lambda\to\infty).
\]

\begin{remark}[Failure of Sobolev seminorm equivalence]
\label{rem:contrast-not-equivalence}
Proposition~\ref{prop:high-frequency-limit} gives
\[
    \inf_{0\ne A\in\mathcal S(\mathbb R)}
    \frac{\mathscr E_d(A)}{\|A'\|_{L^2(\mathbb R)}}=0.
\]
Together with Corollary~\ref{cor:comparison-hdot-one}, this shows that
the square-function seminorm is bounded by, but is not equivalent to,
the homogeneous $\dot H^1$ seminorm on the Schwartz class.
\end{remark}

\section{Kernel autocorrelation and bounded variation}
\label{sec:visible-functional-structure}

The autocorrelation of $K_d$ gives the interaction between jumps of
a profile. We compute it explicitly and prove the sufficient condition
$BV(\mathbb R)\subset\mathscr V_d$.

\subsection{Kernel autocorrelation and bounded variation criterion}
\label{subsec:bv-visible-criterion}

The autocorrelation is the Gramian entry for two translates of $K_d$
separated by $h$.

\begin{proposition}[Autocorrelation of the logarithmic kernel]
\label{prop:kernel-autocorrelation}
For $h\in\mathbb R$, define
\[
    C_d(h)
    =
    \int_{\mathbb R}K_d(\sigma)K_d(\sigma+h)\,\mathrm{d}\sigma.
\]
Then
\begin{equation}
    C_d(h)
    =
    \frac{\Gamma(d)}{\Gamma(d/2)^2}
    \frac{e^{dh/2}}{(1+e^h)^d}
    =
    \frac{\Gamma(d)}{2^d\Gamma(d/2)^2}
    \operatorname{sech}^d(h/2).
    \label{eq:kernel-autocorrelation}
\end{equation}
In particular,
\begin{equation}
    C_d(0)
    =
    \|K_d\|_{L^2(\mathbb R)}^2
    =
    \frac{\Gamma(d)}{2^d\Gamma(d/2)^2}.
    \label{eq:kernel-autocorrelation-zero}
\end{equation}
\end{proposition}

\begin{proof}
Multiplying the two kernel factors gives
\[
    C_d(h)=\frac{e^{dh/2}}{4^d\Gamma(d/2)^2}
    \int_{\mathbb R}e^{d\sigma}
    \exp\!\left(-\frac{1+e^h}{4}e^\sigma\right)\,\mathrm{d}\sigma.
\]
With $y=(1+e^h)e^\sigma/4$, this becomes
\[
    C_d(h)=\frac{\Gamma(d)}{\Gamma(d/2)^2}
    \frac{e^{dh/2}}{(1+e^h)^d}.
\]
Since $1+e^h=2e^{h/2}\cosh(h/2)$, this is
\eqref{eq:kernel-autocorrelation}. Setting $h=0$ gives
\eqref{eq:kernel-autocorrelation-zero}.
\end{proof}

\begin{proposition}[Bounded variation and finite square-function energy]
\label{prop:bv-visible-class}
If $A\in BV(\mathbb R)$, then $A\in\mathscr V_d$. Moreover,
\begin{equation}
    \mathscr E_d(A)
    \leq
    \|K_d\|_{L^2(\mathbb R)}|DA|(\mathbb R),
    \label{eq:bv-visible-energy-bound}
\end{equation}
where $DA$ is the distributional derivative of $A$ and $|DA|(\mathbb R)$
is its total variation.
\end{proposition}

\begin{proof}
By our convention for $BV$, $A$ is bounded and $DA$ is a finite
measure. Since $e^{-\varepsilon e^s}e^{ds/2}$ is integrable for every
$\varepsilon>0$, we have $A\in\mathscr G_d$.

Let $\psi\in C_c^\infty(\mathbb R)$ and put
$\Psi(s)=\int_{\mathbb R}K_d(s-\tau)\psi(\tau)\,\mathrm{d}\tau$.
The kernel and its first derivative belong to $L^1$; thus $\Psi$ is
bounded, smooth, and $\Psi,\Psi'\in L^1$. Fubini's theorem and
integration by parts in $\tau$ give
\[
    \langle\partial_\tau T_dA,\psi\rangle
    =-\int_{\mathbb R} A(s)\Psi'(s)\,\mathrm{d}s.
\]
To integrate by parts in $s$, choose $\chi\in C_c^\infty(\mathbb R)$
with $0\leq\chi\leq1$, equal to one on $[-1,1]$, and set
$\chi_R(s)=\chi(s/R)$. The definition of $DA$ gives
\[
    -\int_{\mathbb R}A(s)(\chi_R\Psi)'(s)\,\mathrm{d}s
    =\int_{\mathbb R}\chi_R(s)\Psi(s)\,\mathrm d(DA)(s).
\]
Dominated convergence applies to the term $A\chi_R\Psi'$ and to the
integral against $DA$, since $A$ and $\Psi$ are bounded, $\Psi'\in L^1$,
and $DA$ has finite variation. The remaining term satisfies
\[
    \left|\int_{\mathbb R}A\chi_R'\Psi\,\mathrm{d}s\right|
    \leq R^{-1}\|A\|_\infty\|\chi'\|_\infty\|\Psi\|_1\longrightarrow0.
\]
Hence $\langle\partial_\tau T_dA,\psi\rangle=\int\Psi\,\mathrm d(DA)$.
Fubini's theorem (using the bounded kernel and finite measure) now gives
\[
    \partial_\tau T_dA(\tau)=\int_{\mathbb R}K_d(s-\tau)\,\mathrm d(DA)(s)
    =(\check K_d*DA)(\tau)
\]
in $\mathcal D'(\mathbb R)$. Minkowski's integral inequality yields
\[
    \|\check K_d*DA\|_2
    \leq\int_{\mathbb R}\|K_d(s-\cdot)\|_2\,\mathrm d|DA|(s)
    =\|K_d\|_2|DA|(\mathbb R).
\]
The right-hand side is finite by \eqref{eq:kernel-autocorrelation-zero},
which proves both membership in $\mathscr V_d$ and the estimate.
\end{proof}

\begin{remark}[Profiles with singular variation]
\label{rem:bv-covers-singular-profiles}
The preceding criterion covers, in particular, finite steps, finite
plateaus, and compactly localized profiles of bounded variation with a
singular part, such as a Cantor function extended constantly outside a
compact interval. For such profiles the trace derivative is given by
\[
    \partial_\tau T_dA=\check K_d*DA,
\]
where $DA$ is a finite measure and $\check K_d\in L^2(\mathbb R)$.
\end{remark}

\section{Logarithmic blocks and annular stability}
\label{sec:annular-blocks-discrete-thresholds}

We compute the square-function energy for step profiles and establish
a characterization for infinite profiles on a fixed logarithmic lattice.

\subsection{Exact computations for jumps and blocks}
\label{subsec:exact-jump-block-calculations}

The following formulas express the energy in terms of jumps and their
interactions through the kernel autocorrelation.

\subsubsection{Elementary jumps}

\begin{proposition}[Exact logarithmic steps]
\label{prop:exact-logarithmic-steps}
Let $a\in\mathbb R$ and let
\[
    A_a(s)=\mathbf 1_{[a,\infty)}(s).
\]
Then $A_a\in\mathscr G_d\cap\mathscr V_d$. Moreover,
\begin{equation}
    T_dA_a(\tau)
    =
    \int_{a-\tau}^{\infty}K_d(\sigma)\,\mathrm{d}\sigma,
    \label{eq:exact-step-trace}
\end{equation}
and
\begin{equation}
    \partial_\tau T_dA_a(\tau)
    =
    K_d(a-\tau).
    \label{eq:exact-step-derivative}
\end{equation}
In particular,
\begin{equation}
    \mathscr E_d(A_a)^2
    =
    \|K_d\|_{L^2(\mathbb R)}^2
    =
    \frac{\Gamma(d)}{2^d\Gamma(d/2)^2}.
    \label{eq:exact-step-energy}
\end{equation}
The square-function energy of $A_a$ is independent of the position of the jump.
\end{proposition}

\begin{proof}
The profile $A_a$ is bounded and has finite total variation, so
Proposition~\ref{prop:bv-visible-class} gives $A_a\in\mathscr G_d\cap\mathscr V_d$.
In the logarithmic convolution formula, $A_a(\tau+\sigma)$ equals one
precisely when $\sigma\geq a-\tau$, which gives
\eqref{eq:exact-step-trace}. Differentiating the lower endpoint yields
\eqref{eq:exact-step-derivative}. Translation and reflection preserve the
$L^2$ norm, so \eqref{eq:kernel-autocorrelation-zero} gives
\eqref{eq:exact-step-energy}.
\end{proof}

\subsubsection{Plateaus and finite blocks}

\begin{proposition}[Exact finite logarithmic plateaus]
\label{prop:exact-finite-plateaus}
Let $a<b$ and
\[
    A_{a,b}(s)=\mathbf 1_{[a,b]}(s).
\]
Then $A_{a,b}\in\mathscr G_d\cap\mathscr V_d$. Moreover,
\begin{equation}
    T_dA_{a,b}(\tau)
    =
    \int_{a-\tau}^{b-\tau}K_d(\sigma)\,\mathrm{d}\sigma,
    \label{eq:finite-plateau-trace}
\end{equation}
and
\begin{equation}
    \partial_\tau T_dA_{a,b}(\tau)
    =
    K_d(a-\tau)-K_d(b-\tau).
    \label{eq:finite-plateau-derivative}
\end{equation}
In particular,
\begin{equation}
    \mathscr E_d(A_{a,b})^2
    =
    2C_d(0)-2C_d(b-a),
    \label{eq:finite-plateau-energy-correlation}
\end{equation}
that is,
\begin{equation}
    \mathscr E_d(A_{a,b})^2
    =
    \frac{2\Gamma(d)}{2^d\Gamma(d/2)^2}
    \left[
        1-
        \operatorname{sech}^d\left(\frac{b-a}{2}\right)
    \right].
    \label{eq:finite-plateau-energy}
\end{equation}
\end{proposition}

\begin{proof}
Up to equality almost everywhere, $A_{a,b}=A_a-A_b$. The trace and
its derivative follow by subtracting the corresponding formulas in
Proposition~\ref{prop:exact-logarithmic-steps}. In particular,
$A_{a,b}\in\mathscr V_d$. Expanding the squared $L^2$ norm gives
\[
    \mathscr E_d(A_{a,b})^2
    =2\|K_d\|_2^2-2\int_{\mathbb R}K_d(a-\tau)K_d(b-\tau)\,\mathrm{d}\tau
    =2C_d(0)-2C_d(b-a).
\]
The last equality follows by $\sigma=a-\tau$ and the definition of
$C_d$. Its explicit formula \eqref{eq:kernel-autocorrelation} yields
\eqref{eq:finite-plateau-energy}.
\end{proof}

\begin{remark}[Interpretation of finite plateaus]
\label{rem:finite-plateau-interpretation}
The square-function energy of a finite plateau records the two transitions at the
endpoints and their interaction through $C_d(b-a)$. In particular,
\[
    \mathscr E_d(A_{a,b})^2
    \longrightarrow
    2\|K_d\|_{L^2(\mathbb R)}^2
    \qquad\text{as } b-a\to\infty.
\]
Thus two widely separated logarithmic jumps contribute asymptotically as
independent transitions.
\end{remark}

\begin{proposition}[Finite logarithmic blocks]
\label{prop:finite-logarithmic-blocks}
Let $\ell>0$, let $m,n\in\mathbb Z$ with $m\leq n$, and let
$a_m,\ldots,a_n\in\mathbb C$. Define
\[
    A(s)
    =
    \sum_{k=m}^n a_k\mathbf 1_{[k\ell,(k+1)\ell)}(s).
\]
Let
\[
    x_k=k\ell,
    \qquad m\leq k\leq n+1,
\]
and define the jumps
\[
    h_m=a_m,
    \qquad
    h_k=a_k-a_{k-1}\quad(m+1\leq k\leq n),
    \qquad
    h_{n+1}=-a_n.
\]
Then $A\in\mathscr G_d\cap\mathscr V_d$ and
\begin{equation}
    \partial_\tau T_dA(\tau)
    =
    \sum_{k=m}^{n+1}h_k K_d(x_k-\tau).
    \label{eq:finite-blocks-derivative}
\end{equation}
In particular,
\begin{equation}
    \mathscr E_d(A)^2
    =
    \sum_{j=m}^{n+1}\sum_{k=m}^{n+1}
    h_j\overline{h_k} C_d(x_k-x_j),
    \label{eq:finite-blocks-energy}
\end{equation}
where $C_d$ is the autocorrelation defined in
Proposition~\ref{prop:kernel-autocorrelation}. Equivalently,
\begin{equation}
    \mathscr E_d(A)^2
    =
    \sum_{j=m}^{n+1}\sum_{k=m}^{n+1}
    h_j\overline{h_k} C_d((k-j)\ell).
    \label{eq:finite-blocks-energy-lattice}
\end{equation}
\end{proposition}

\begin{proof}
The profile is compactly supported and locally integrable, so
$A\in\mathscr G_d$. It satisfies
\[
    A=\sum_{k=m}^{n+1}h_k\mathbf 1_{[x_k,\infty)}.
\]
By Proposition~\ref{prop:exact-logarithmic-steps} and linearity,
\eqref{eq:finite-blocks-derivative} holds. The finite sum belongs to
$L^2$, so $A\in\mathscr V_d$. Expanding its squared norm and setting
$\sigma=x_j-\tau$ in each integral gives
\[
    \mathscr E_d(A)^2=\sum_{j,k=m}^{n+1}h_j\overline{h_k}
    \int_{\mathbb R}K_d(\sigma)K_d(\sigma+x_k-x_j)\,\mathrm{d}\sigma.
\]
The integral is $C_d(x_k-x_j)=C_d((k-j)\ell)$, giving both identities.
\end{proof}

\begin{remark}[Discrete form on the jumps]
\label{rem:finite-blocks-discrete-form}
The identity \eqref{eq:finite-blocks-energy-lattice} shows that, for
finite logarithmic blocks, the square-function energy acts on the jumps $h_k$ and
not on the levels $a_k$ separately. The interaction between two jumps
separated by $|k-j|$ blocks is given by $C_d((k-j)\ell)$, which decays
exponentially as $|k-j|\to\infty$.
\end{remark}

\subsubsection{Finite annular profiles}

\begin{proposition}[Finite annular profiles]
\label{prop:finite-annular-profiles}
Let $m,n\in\mathbb Z$ with $m\leq n$, and let
$a_m,\ldots,a_n\in\mathbb C$. Define the radial datum
\[
    u_0(x)
    =
    \sum_{k=m}^n
    a_k\mathbf 1_{\{e^k\leq |x|<e^{k+1}\}}(x).
\]
Then $u_0$ is of the form
\[
    u_0(x)=A(\log |x|^2),
\]
where
\[
    A(s)
    =
    \sum_{k=m}^n a_k\mathbf 1_{[2k,2k+2)}(s).
\]
In particular, $A\in\mathscr G_d\cap\mathscr V_d$.

Define
\[
    x_k=2k,
    \qquad m\leq k\leq n+1,
\]
and the annular jumps
\[
    h_m=a_m,
    \qquad
    h_k=a_k-a_{k-1}\quad(m+1\leq k\leq n),
    \qquad
    h_{n+1}=-a_n.
\]
Then the logarithmic time derivative of the pointwise heat solution is given by
\begin{equation}
    \partial_\tau e^{e^\tau\Delta}u_0(0)
    =
    \sum_{k=m}^{n+1}h_k K_d(2k-\tau).
    \label{eq:finite-annular-derivative}
\end{equation}
Moreover,
\begin{equation}
    g_\Delta(u_0)(0)^2
    =
    \mathscr E_d(A)^2
    =
    \sum_{j=m}^{n+1}\sum_{k=m}^{n+1}
    h_j\overline{h_k} C_d(2(k-j)).
    \label{eq:finite-annular-energy}
\end{equation}
\end{proposition}

\begin{proof}
For $x\neq0$, the condition $e^k\leq |x|<e^{k+1}$ is equivalent to
$2k\leq\log |x|^2<2k+2$. Thus Proposition~\ref{prop:finite-logarithmic-blocks}
with $\ell=2$ applies, and Theorem~\ref{thm:logarithmic-convolution}
identifies its trace with $e^{e^\tau\Delta}u_0(0)$. The energy identity
then follows from Lemma~\ref{lem:temporal-visible-energy-identity}.
\end{proof}

\subsection{Gaussian admissibility and infinite energy}
\label{subsec:infinite-annular-structure}

We first give a weighted summability criterion for Gaussian
admissibility and an example with infinite square-function energy.

\begin{proposition}[Gaussian condition for infinite annular blocks]
\label{prop:infinite-annular-gaussian-condition}
Let $(a_k)_{k\in\mathbb Z}$ be a complex sequence and define
\[
    A(s)
    =
    \sum_{k\in\mathbb Z}
    a_k\mathbf 1_{[2k,2k+2)}(s).
\]
Then $A\in\mathscr G_d$ if and only if, for every $\varepsilon>0$,
\begin{equation}
    \sum_{k\in\mathbb Z}
    |a_k|
    \int_{2k}^{2k+2}
    e^{-\varepsilon e^s}e^{ds/2}\,\mathrm{d}s
    <
    \infty.
    \label{eq:infinite-annular-gaussian-condition}
\end{equation}

Moreover, let $1\leq p\leq\infty$ and let $q$ be its conjugate exponent. If
there exists $\beta\in[0,d)$ such that
\begin{equation}
    \bigl(|a_k|e^{\beta k}\bigr)_{k\leq0}
    \in \ell^p(\mathbb Z_{\leq0}),
    \label{eq:negative-tail-holder-condition}
\end{equation}
and, for every $\eta>0$,
\begin{equation}
    \bigl(|a_k|e^{-\eta e^{2k}}\bigr)_{k\geq0}
    \in \ell^p(\mathbb Z_{\geq0}),
    \label{eq:positive-tail-holder-condition}
\end{equation}
then $A\in\mathscr G_d$.

In particular, if $a_k=0$ for every $k<0$ and
\[
    (a_k)_{k\geq0}\in\ell^p(\mathbb Z_{\geq0})
\]
for some $1\leq p\leq\infty$, then $A\in\mathscr G_d$. Also, if
$(a_k)_{k\in\mathbb Z}\in\ell^\infty(\mathbb Z)$, then
$A\in\mathscr G_d$.
\end{proposition}

\begin{proof}
The intervals $[2k,2k+2)$ partition $\mathbb R$, so
\eqref{eq:infinite-annular-gaussian-condition} is precisely
$p_{d,\varepsilon}(A)<\infty$. For fixed $\varepsilon>0$ write
\[
    w_{k,\varepsilon}=\int_{2k}^{2k+2}
    e^{-\varepsilon e^s}e^{ds/2}\,\mathrm{d}s.
\]
For $k\leq0$, $w_{k,\varepsilon}\lesssim_d e^{dk}$, and hence
$(e^{-\beta k}w_{k,\varepsilon})_{k\leq0}\in\ell^q$ since
$d-\beta>0$. For $k\geq0$,
$w_{k,\varepsilon}\leq2e^de^{dk}e^{-\varepsilon e^{2k}}$.
Taking $\eta=\varepsilon/2$ gives
$(e^{\eta e^{2k}}w_{k,\varepsilon})_{k\geq0}\in\ell^q$ by
superexponential decay. Both assertions include $q=\infty$.
Hölder's inequality, applied with the factors in
\eqref{eq:negative-tail-holder-condition} and
\eqref{eq:positive-tail-holder-condition}, respectively, proves that
$\sum_k |a_k|w_{k,\varepsilon}<\infty$.
The two particular cases follow by taking $\beta=0$ and observing
that multiplication by $e^{-\eta e^{2k}}\leq1$ preserves $\ell^p$.
\end{proof}

\begin{remark}[Not every block profile belongs to $\mathscr G_d$]
\label{rem:not-every-simple-function-in-Gd}
Gaussian admissibility can fail at $s\to-\infty$, where the factor
$e^{-\varepsilon e^s}$ tends to one.

For example, define
\[
    A(s)
    =
    \sum_{k\leq0}
    e^{-2dk}\mathbf 1_{[2k,2k+2)}(s).
\]
Then $A$ is a locally integrable profile that is constant on blocks, but
$A\notin\mathscr G_d$. Indeed, for every $\varepsilon>0$,
\[
    p_{d,\varepsilon}(A)
    \geq
    \sum_{k\leq0}
    e^{-2dk}
    \int_{2k}^{2k+1}
    e^{-\varepsilon e^s}e^{ds/2}\,\mathrm{d}s.
\]
If $s\in[2k,2k+1]$ and $k\leq0$, then $e^s\leq e$ and therefore
\[
    e^{-\varepsilon e^s}\geq e^{-\varepsilon e}.
\]
Moreover,
\[
    \int_{2k}^{2k+1}e^{ds/2}\,\mathrm{d}s
    =
    c_d e^{dk},
\]
with a constant $c_d>0$. Thus
\[
    p_{d,\varepsilon}(A)
    \geq
    c_{d,\varepsilon}
    \sum_{k\leq0}e^{-2dk}e^{dk}
    =
    c_{d,\varepsilon}
    \sum_{k\leq0}e^{-dk}
    =
    \infty.
\]
Therefore $A\notin\mathscr G_d$.
\end{remark}

\begin{proposition}[Gaussian profile with infinite square-function energy]
\label{prop:gaussian-not-visible-example}
Define
\[
    A(s)=\sum_{n=1}^{\infty}\mathbf 1_{[2n,\infty)}(s).
\]
Then $A\in\mathscr G_d$, but $A\notin\mathscr V_d$.
\end{proposition}

\begin{proof}
The profile has at most linear growth as $s\to+\infty$ and is zero
for $s<2$, so $A\in\mathscr G_d$. Its finite partial sums converge
to $A$ in every $p_{d,\varepsilon}$ by dominated convergence.
The exact step formula and Lemma~\ref{lem:logarithmic-trace-regularization}
therefore give
\[
    \partial_\tau T_dA(\tau)=\sum_{n\geq1}K_d(2n-\tau),
\]
with locally uniform convergence. Since $K_d$ is positive and
continuous, $c_d:=\min_{[-1,0]}K_d>0$. On each interval $[2n,2n+1]$
the sum is at least $c_d$. These intervals are disjoint, and hence
$\int_{\mathbb R}|\partial_\tau T_dA|^2\,\mathrm{d}\tau\geq
\sum_{n\geq1}c_d^2=\infty$.
\end{proof}

\subsection{Characterization of fixed-step profiles}
\label{subsec:infinite-logarithmic-blocks}

We begin with the Riesz bounds for the kernel translates. The Fourier
argument follows the standard criterion for shift-invariant spaces
\cite{RonShen1995,Christensen2016} and yields the periodized Gamma symbol.

\begin{lemma}[Stability of the discrete translates of $K_d$]
\label{lem:kernel-discrete-riesz}
Let $\ell>0$ and define
\[
    \Phi_k(\tau)=K_d(k\ell-\tau),
    \qquad k\in\mathbb Z.
\]
Then there exist constants
\[
    0<c_{d,\ell}\leq C_{d,\ell}<\infty
\]
such that, for every finitely supported sequence
$h=(h_k)_{k\in\mathbb Z}$ of complex scalars,
\[
    c_{d,\ell}
    \sum_{k\in\mathbb Z}|h_k|^2
    \leq
    \left\|
        \sum_{k\in\mathbb Z}h_k\Phi_k
    \right\|_{L^2(\mathbb R)}^2
    \leq
    C_{d,\ell}
    \sum_{k\in\mathbb Z}|h_k|^2.
\]
Equivalently, if
\[
    C_d(r)
    =
    \int_{\mathbb R}K_d(\sigma)K_d(\sigma+r)\,\mathrm{d}\sigma,
\]
then the quadratic form
\[
    Q_{d,\ell}(h)
    =
    \sum_{j,k\in\mathbb Z}
    h_j\overline{h_k} C_d(\ell(k-j))
\]
is equivalent to the squared $\ell^2(\mathbb Z)$ norm on finitely supported
sequences.
\end{lemma}

\begin{proof}
Set
\[
    \phi(\tau):=K_d(-\tau).
\]
Then
\[
    \Phi_k(\tau)=K_d(k\ell-\tau)=\phi(\tau-k\ell).
\]
With the Fourier convention \eqref{eq:fourier-convention},
\[
    \widehat\phi(\xi)=\widehat K_d(-\xi).
\]
By \eqref{eq:gamma-transform-kernel},
\[
    \widehat K_d(\xi)
    =
    4^{-i\xi}
    \frac{\Gamma(d/2-i\xi)}{\Gamma(d/2)}.
\]
Since the Gamma function has no zeros \cite{Olver1997,WhittakerWatson1996},
$\widehat\phi$ does not vanish on $\mathbb R$. Moreover, by Stirling's formula on vertical lines,
$\widehat\phi$ has exponential decay.

Let
\[
    \Omega_\ell:=\frac{2\pi}{\ell}.
\]
Define the periodized symbol
\[
    P_{d,\ell}(\xi)
    :=
    \sum_{n\in\mathbb Z}
    |\widehat\phi(\xi+n\Omega_\ell)|^2,
    \qquad
    \xi\in[0,\Omega_\ell].
\]
The series converges uniformly, by the exponential decay of
$\widehat\phi$. Therefore $P_{d,\ell}$ is continuous. Moreover,
$P_{d,\ell}(\xi)>0$ for every $\xi\in[0,\Omega_\ell]$, because all summands
are nonnegative and $\widehat\phi$ does not vanish. By compactness, there
exist constants
\[
    0<c_{d,\ell}\leq C_{d,\ell}<\infty
\]
such that
\[
    c_{d,\ell}
    \leq
    P_{d,\ell}(\xi)
    \leq
    C_{d,\ell},
    \qquad
    \xi\in[0,\Omega_\ell].
\]

Let $h=(h_k)$ be finitely supported and set
\[
    B(\xi):=\sum_k h_ke^{-ik\ell\xi}.
\]
Then $B$ is $\Omega_\ell$-periodic and
\[
    \widehat{
        \sum_k h_k\phi(\cdot-k\ell)
    }(\xi)
    =
    \widehat\phi(\xi)B(\xi).
\]
By Plancherel and fiber decomposition,
\[
\begin{aligned}
    \left\|
        \sum_k h_k\phi(\cdot-k\ell)
    \right\|_{L^2(\mathbb R)}^2
    &=
    \frac1{2\pi}
    \int_{\mathbb R}
    |\widehat\phi(\xi)|^2|B(\xi)|^2\,\mathrm{d}\xi  \\
    &=
    \frac1{2\pi}
    \int_0^{\Omega_\ell}
    |B(\xi)|^2P_{d,\ell}(\xi)\,\mathrm{d}\xi.
\end{aligned}
\]
Since
\[
    \int_0^{\Omega_\ell}|B(\xi)|^2\,\mathrm{d}\xi
    =
    \frac{2\pi}{\ell}
    \sum_k|h_k|^2,
\]
we obtain
\[
    c'_{d,\ell}
    \sum_k|h_k|^2
    \leq
    \left\|
        \sum_k h_k\phi(\cdot-k\ell)
    \right\|_{L^2(\mathbb R)}^2
    \leq
    C'_{d,\ell}
    \sum_k|h_k|^2.
\]
Since $\phi(\tau-k\ell)=K_d(k\ell-\tau)$, this proves the Riesz estimate
for $\Phi_k$.

Finally, for finitely supported $h$,
\[
\begin{aligned}
    \left\|
        \sum_k h_kK_d(k\ell-\tau)
    \right\|_{L^2(\mathbb R)}^2
    &=
    \sum_{j,k}
    h_j\overline{h_k}
    \int_{\mathbb R}
    K_d(j\ell-\tau)K_d(k\ell-\tau)\,\mathrm{d}\tau  \\
    &=
    \sum_{j,k}
    h_j\overline{h_k}
    C_d(\ell(k-j)).
\end{aligned}
\]
This is the form in the statement; its equivalence with the squared
$\ell^2$ norm follows from the Riesz estimate already proved.
\end{proof}

\begin{proposition}[Optimal Riesz bounds and their asymptotics]
\label{prop:optimal-riesz-bounds}
Let $c_{d,\ell}^{\mathrm{opt}}$ and $C_{d,\ell}^{\mathrm{opt}}$ denote,
respectively, the largest lower and the smallest upper constant in
Lemma~\ref{lem:kernel-discrete-riesz}. With
\[
    q_d(\xi)=\frac{|\Gamma(d/2+i\xi)|^2}{\Gamma(d/2)^2},
    \qquad
    P_{d,\ell}(\xi)=\sum_{n\in\mathbb Z}q_d(\xi+2\pi n/\ell),
\]
one has
\begin{equation}
    c_{d,\ell}^{\mathrm{opt}}=\frac1\ell\min_{\xi\in\mathbb R}P_{d,\ell}(\xi),
    \qquad
    C_{d,\ell}^{\mathrm{opt}}=\frac1\ell\max_{\xi\in\mathbb R}P_{d,\ell}(\xi).
    \label{eq:optimal-riesz-bounds}
\end{equation}
As $\ell\downarrow0$,
\begin{equation}
    c_{d,\ell}^{\mathrm{opt}}\asymp_d
    \ell^{-d}e^{-\pi^2/\ell},
    \qquad C_{d,\ell}^{\mathrm{opt}}\sim\ell^{-1}.
    \label{eq:riesz-fine-scale}
\end{equation}
The same optimal constants apply if the coefficient sequences are
restricted to be real.
\end{proposition}

\begin{proof}
In the proof of Lemma~\ref{lem:kernel-discrete-riesz}, the ratio of the
squared norm of the sum of translates to $\sum_k|h_k|^2$ is
\[
    \frac1\ell\,
    \frac{\int_0^{2\pi/\ell}P_{d,\ell}(\xi)|B(\xi)|^2\,\mathrm{d}\xi}
         {\int_0^{2\pi/\ell}|B(\xi)|^2\,\mathrm{d}\xi},
    \qquad B(\xi)=\sum_k h_ke^{-ik\ell\xi}.
\]
Continuity and periodicity of the symbol give the bounds in
\eqref{eq:optimal-riesz-bounds}. To see optimality, take nonzero $L^2$
functions supported in arbitrarily small neighborhoods (on the frequency
torus) of a minimizer or maximizer of the symbol and approximate them in
$L^2$ by trigonometric polynomials. Boundedness of the symbol ensures
convergence of the displayed quotient for each such approximation; the
neighborhoods can then shrink to the selected extremum. The complex and
real optimal constants agree: for real sequences $u,v$ and $h=u+iv$,
both the squared synthesis norm (the translates are real) and the
squared coefficient norm split into the sum of their values on $u$ and
$v$. Thus a bound on real sequences is also a bound on complex sequences.

Set $L=\pi/\ell$ and consider $\xi\in[-L,L]$. The Gamma asymptotics and
nonvanishing give
\[
    q_d(\xi)\asymp_d (1+|\xi|)^{d-1}e^{-\pi|\xi|},
    \qquad \xi\in\mathbb R.
\]
Indeed the comparison follows from Stirling's formula for large
$|\xi|$ and continuity and strict positivity on compact intervals.
For $0\leq r\leq L$, the minimum of
$(1+r)^{d-1}e^{-\pi r}$ on this interval occurs at an endpoint, since
its logarithm is concave. For all sufficiently large $L$ (depending
only on $d$), the smaller endpoint value is $(1+L)^{d-1}e^{-\pi L}$.
Keeping the central term of the symbol therefore gives
\[
    \min P_{d,\ell}\gtrsim_d L^{d-1}e^{-\pi L}.
\]
Conversely, at $\xi=L$ the terms have arguments $(2n+1)L$. For $L\geq1$,
\[
\begin{aligned}
    P_{d,\ell}(L)
    &\lesssim_d \sum_{j=0}^{\infty}(1+(2j+1)L)^{d-1}e^{-\pi(2j+1)L}\\
    &\lesssim_d L^{d-1}e^{-\pi L}
        \sum_{j=0}^{\infty}(2j+1)^{d-1}e^{-2\pi j}
     \lesssim_d L^{d-1}e^{-\pi L}.
\end{aligned}
\]
This proves the first estimate in \eqref{eq:riesz-fine-scale} after
multiplying by $\ell^{-1}$.

Finally, $q_d(\xi)\leq1$ by the mass-one property of $K_d$, and
$P_{d,\ell}(0)\geq q_d(0)=1$. For $|\xi|\leq L$ and $n\neq0$,
\[
    (2|n|-1)L\leq|\xi+2nL|\leq(2|n|+1)L.
\]
The same comparison and summation as above give, uniformly on this
interval, $\sum_{n\neq0}q_d(\xi+2nL)\lesssim_d L^{d-1}e^{-\pi L}$.
Thus $1\leq\max P_{d,\ell}\leq1+O_d(L^{d-1}e^{-\pi L})$, which gives
the upper-bound asymptotic in \eqref{eq:riesz-fine-scale}.
\end{proof}

We next use this stability to close the passage from distributional
convergence to strong convergence in $L^2$.

\begin{lemma}[$L^2$ rigidity for the translates of $K_d$]
\label{lem:L2-rigidity-Kd-translates}
Let $\ell>0$ and let $(h_k)_{k\in\mathbb Z}$ be a scalar sequence. Assume
that the symmetric truncated sums
\[
    S_N(\tau)
    :=
    \sum_{|k|\leq N}h_kK_d(k\ell-\tau)
\]
converge in $\mathcal D'(\mathbb R)$ to a function
$F\in L^2(\mathbb R)$. Then
\[
    (h_k)_{k\in\mathbb Z}\in\ell^2(\mathbb Z).
\]
Moreover,
\[
    S_N\to F
    \qquad\text{in }L^2(\mathbb R),
\]
and there exists a constant $C=C(d,\ell)\geq1$ such that
\[
    C^{-1}\sum_{k\in\mathbb Z}|h_k|^2
    \leq
    \|F\|_{L^2(\mathbb R)}^2
    \leq
    C\sum_{k\in\mathbb Z}|h_k|^2.
\]
\end{lemma}

\begin{proof}
Set $\alpha=d/2$, $\lambda=e^\ell>1$, and introduce the auxiliary
variable $x=e^{-\tau}/4\in(0,\infty)$. By
\eqref{eq:logarithmic-kernel-prelim},
\[
    K_d(k\ell-\tau)
    =
    \frac{x^\alpha}{\Gamma(\alpha)}
    \lambda^{\alpha k}e^{-\lambda^k x}.
\]
Define
\[
    b_k:=\lambda^{\alpha k}h_k,
    \qquad
    f_N(x):=\sum_{|k|\leq N}b_ke^{-\lambda^k x},
    \qquad
    f(x):=\Gamma(\alpha)x^{-\alpha}F(-\log(4x)).
\]
The change of variables $\tau=-\log(4x)$ is a smooth diffeomorphism
from $(0,\infty)$ onto $\mathbb R$. Pullback by this diffeomorphism
and multiplication by $\Gamma(\alpha)x^{-\alpha}$ are continuous on
the corresponding distribution spaces. Hence the hypothesis implies
\[
    f_N\to f
    \qquad\text{in }\mathcal D'(0,\infty).
\]
We work in the auxiliary Hilbert space
\[
    X:=L^2((0,\infty),x^{d-1}\,\mathrm dx).
\]
Since $2\alpha=d$ and $|\mathrm d\tau|=\mathrm dx/x$, we have
\[
    \|f\|_X^2=\Gamma(\alpha)^2\|F\|_{L^2(\mathbb R)}^2.
\]
In particular, $f\in X$.

\medskip
\noindent\emph{Preliminary bounds on the coefficients.}
For each $\varepsilon>0$, choose nonnegative functions
$\varphi,\psi\in C_c^\infty(0,\infty)$ with integral one, supported in
$(0,\varepsilon/2)$ and $(\varepsilon,2\varepsilon)$, respectively.
For $N\geq1$ and $\eta\in\{\varphi,\psi\}$, put
\[
    P_N(\eta):=\int_0^\infty e^{-\lambda^N x}\eta(x)\,\mathrm dx,
    \qquad
    M_N(\eta):=\int_0^\infty e^{-\lambda^{-N}x}\eta(x)\,\mathrm dx.
\]
Since $f_N-f_{N-1}\to0$ in $\mathcal D'(0,\infty)$,
\[
    b_NP_N(\eta)+b_{-N}M_N(\eta)\to0,
    \qquad \eta\in\{\varphi,\psi\}.
\]
The support conditions give
\[
    P_N(\varphi)\geq e^{-(\varepsilon/2)\lambda^N},
    \qquad
    P_N(\psi)\leq e^{-\varepsilon\lambda^N}.
\]
Thus $r_N:=P_N(\psi)/P_N(\varphi)\to0$. Also, by dominated
convergence, $M_N(\varphi)\to1$ and $M_N(\psi)\to1$. Subtracting
$r_N$ times the relation for $\varphi$ from that for $\psi$ yields
\[
    b_{-N}\big(M_N(\psi)-r_N M_N(\varphi)\big)\to0.
\]
The factor in parentheses tends to one, so $b_{-N}\to0$. The
relation for $\varphi$ then gives $b_NP_N(\varphi)\to0$.
Consequently, for some finite constants $B_0$ and $B_\varepsilon$,
\[
    |b_k|\leq B_0\quad(k\leq0),
    \qquad
    |b_k|e^{-\varepsilon\lambda^k}
    \leq B_\varepsilon e^{-(\varepsilon/2)\lambda^k}
    \quad(k\geq1).
\]
These constants may depend on the sequence, on $d,\ell$, and, in the
second estimate, on $\varepsilon$ and the chosen test functions. No
uniform estimate on them is required.

\medskip
\noindent\emph{Regularization by translations.}
For $a\geq0$, define $U_a v(x):=v(x+a)$ on $X$. Since $d\geq1$,
\[
\begin{aligned}
    \|U_a v\|_X^2
    &=\int_a^\infty |v(y)|^2(y-a)^{d-1}\,\mathrm dy \\
    &\leq\int_a^\infty |v(y)|^2y^{d-1}\,\mathrm dy
    \leq\|v\|_X^2.
\end{aligned}
\]
Each $U_a$ also acts continuously on $\mathcal D'(0,\infty)$: its
transpose on test functions sends $\eta$ to the zero extension of
$\eta(\cdot-a)$ from $(a,\infty)$, which belongs to
$C_c^\infty(0,\infty)$.

Fix an integer $m>\alpha$, depending only on $d$. For
$\varepsilon,R>0$, let
\[
    B_{\varepsilon,R}:=U_\varepsilon(I-U_R)^m.
\]
The contractivity of the translations gives
$\|B_{\varepsilon,R}v\|_X\leq 2^m\|v\|_X$ uniformly in
$\varepsilon,R>0$. Moreover, $B_{\varepsilon,R}$ is continuous on
$\mathcal D'(0,\infty)$, being a finite linear combination of
translations. Since $U_a(e^{-\lambda^k x})=e^{-a\lambda^k}e^{-\lambda^k x}$,
we obtain
\[
    B_{\varepsilon,R}f_N(x)
    =\sum_{|k|\leq N}\lambda^{\alpha k}
        h_k^{\varepsilon,R}e^{-\lambda^k x},
    \qquad
    h_k^{\varepsilon,R}
    :=h_ke^{-\varepsilon\lambda^k}(1-e^{-R\lambda^k})^m.
\]
For $k\geq1$, the preliminary bounds imply
\[
    |h_k^{\varepsilon,R}|
    \leq B_\varepsilon\lambda^{-\alpha k}
        e^{-(\varepsilon/2)\lambda^k}.
\]
For $k\leq0$, using $1-e^{-y}\leq y$ for $y\geq0$, we have
\[
    |h_k^{\varepsilon,R}|
    \leq B_0R^m\lambda^{(m-\alpha)k}.
\]
Both bounds are square summable on the respective half-lines, since
$\lambda>1$ and $m>\alpha$. Thus
$(h_k^{\varepsilon,R})_{k\in\mathbb Z}\in\ell^2(\mathbb Z)$ for each
$\varepsilon,R>0$.

\medskip
\noindent\emph{Uniform estimate and removal of the regularization.}
Let $c_{d,\ell}>0$ and $C_{d,\ell}<\infty$ be the Riesz bounds from
Lemma~\ref{lem:kernel-discrete-riesz}. The square summability just proved
implies that
\[
    S_N^{\varepsilon,R}(\tau)
    :=\sum_{|k|\leq N}h_k^{\varepsilon,R}K_d(k\ell-\tau)
    \to F_{\varepsilon,R}
    \qquad\text{in }L^2(\mathbb R)
\]
for some $F_{\varepsilon,R}\in L^2(\mathbb R)$, and
\[
    c_{d,\ell}\sum_{k\in\mathbb Z}|h_k^{\varepsilon,R}|^2
    \leq\|F_{\varepsilon,R}\|_{L^2(\mathbb R)}^2.
\]
On the other hand, the continuity on distributions gives
$B_{\varepsilon,R}f_N\to B_{\varepsilon,R}f$ in
$\mathcal D'(0,\infty)$. The identity
\[
    S_N^{\varepsilon,R}(\tau)
    =\frac{x^\alpha}{\Gamma(\alpha)}B_{\varepsilon,R}f_N(x),
    \qquad x=e^{-\tau}/4,
\]
and uniqueness of the distributional limit therefore identify
$F_{\varepsilon,R}(\tau)$ with
$x^\alpha B_{\varepsilon,R}f(x)/\Gamma(\alpha)$ almost everywhere.
Using the same norm identity as above, we obtain
\[
\begin{aligned}
    c_{d,\ell}\sum_{k\in\mathbb Z}|h_k^{\varepsilon,R}|^2
    &\leq\|F_{\varepsilon,R}\|_{L^2(\mathbb R)}^2 \\
    &=\Gamma(\alpha)^{-2}\|B_{\varepsilon,R}f\|_X^2 \\
    &\leq 4^m\|F\|_{L^2(\mathbb R)}^2.
\end{aligned}
\]
This estimate is independent of $\varepsilon,R>0$.
Taking $\varepsilon=1/n$ and $R=n$ gives
$h_k^{1/n,n}\to h_k$ for every fixed $k\in\mathbb Z$. Fatou's lemma
on $\mathbb Z$ yields
\[
    \sum_{k\in\mathbb Z}|h_k|^2
    \leq \liminf_{n\to\infty}\sum_{k\in\mathbb Z}|h_k^{1/n,n}|^2
    \leq \frac{4^m}{c_{d,\ell}}\|F\|_{L^2(\mathbb R)}^2
    <\infty.
\]
Hence $(h_k)\in\ell^2(\mathbb Z)$.

Finally, applying Lemma~\ref{lem:kernel-discrete-riesz} to the original
coefficients shows that $S_N$ converges in $L^2(\mathbb R)$ to some
$S\in L^2(\mathbb R)$, with
\[
    c_{d,\ell}\sum_{k\in\mathbb Z}|h_k|^2
    \leq\|S\|_{L^2(\mathbb R)}^2
    \leq C_{d,\ell}\sum_{k\in\mathbb Z}|h_k|^2.
\]
Since convergence in $L^2$ implies convergence in $\mathcal D'$, the
original hypothesis gives $S=F$ by uniqueness. This proves both the
strong convergence and the asserted two-sided estimate, with
$C=\max\{1,c_{d,\ell}^{-1},C_{d,\ell}\}$.
\end{proof}

\begin{lemma}[Convergence of constant-tail truncations]
\label{lem:saturated-truncations-Gd}
Let $\ell>0$ and let
\[
    A(s)=\sum_{k\in\mathbb Z}a_k\mathbf 1_{[k\ell,(k+1)\ell)}(s)
\]
be a profile that is constant on blocks of step $\ell$ and such that
$A\in\mathscr G_d$. For $N\geq1$, define the constant-tail truncation
$A^{(N)}$ by
\[
    A^{(N)}(s)
    :=
    \begin{cases}
        a_{-N}, & s<-N\ell,\\
        A(s), & -N\ell\leq s<N\ell,\\
        a_{N-1}, & s\geq N\ell.
    \end{cases}
\]
Then $A^{(N)}\in BV(\mathbb R)\cap\mathscr G_d$ for every $N$ and
\[
    p_{d,\varepsilon}(A^{(N)}-A)\to0
    \qquad
    \text{as }N\to\infty
\]
for every $\varepsilon>0$. In particular,
$A^{(N)}\to A$ in the topology of $\mathscr G_d$.
\end{lemma}

\begin{proof}
The function $A^{(N)}$ is constant outside a compact interval and has only
finitely many jumps. Therefore $A^{(N)}\in BV(\mathbb R)$. Moreover, since
it is bounded by constants on the tails, we have
$A^{(N)}\in\mathscr G_d$.

Fix $\varepsilon>0$. Since $A^{(N)}=A$ on
$[-N\ell,N\ell)$, it is enough to control the two tails.

On the negative tail,
\[
    \int_{-\infty}^{-N\ell}
    e^{-\varepsilon e^s}
    |A^{(N)}(s)-A(s)|e^{ds/2}\,\mathrm{d}s
    \leq
    |a_{-N}|
    \int_{-\infty}^{-N\ell} e^{ds/2}\,\mathrm{d}s
    +
    \int_{-\infty}^{-N\ell}|A(s)|e^{ds/2}\,\mathrm{d}s.
\]
The second term tends to zero. Indeed, if $s\leq0$, then
\[
    e^{-\varepsilon e^s}\geq e^{-\varepsilon}.
\]
Therefore
\[
    \int_{-\infty}^{0}|A(s)|e^{ds/2}\,\mathrm{d}s
    \leq
    e^\varepsilon
    \int_{-\infty}^{0}
    e^{-\varepsilon e^s}|A(s)|e^{ds/2}\,\mathrm{d}s
    <\infty.
\]
The convergence
\[
    \int_{-\infty}^{-N\ell}|A(s)|e^{ds/2}\,\mathrm{d}s
    \to0
\]
follows from absolute continuity of the integral. For the first term, we
observe that
\[
    |a_{-N}|e^{-dN\ell/2}
    \lesssim_{d,\ell}
    \int_{-N\ell}^{(-N+1)\ell}|A(s)|e^{ds/2}\,\mathrm{d}s.
\]
The right-hand side is the $N$-th term of a convergent series in the
negative tail; therefore it tends to zero. This controls the negative tail.

On the positive tail we write
\[
    \int_{N\ell}^{\infty}
    e^{-\varepsilon e^s}
    |A^{(N)}(s)-A(s)|e^{ds/2}\,\mathrm{d}s
    \leq
    |a_{N-1}|
    \int_{N\ell}^{\infty}e^{-\varepsilon e^s}e^{ds/2}\,\mathrm{d}s
    +
    \int_{N\ell}^{\infty}
    e^{-\varepsilon e^s}|A(s)|e^{ds/2}\,\mathrm{d}s.
\]
The second term tends to zero by the integrability defining
$A\in\mathscr G_d$. For the first term we use the superexponential decay of
the weight. There exists a constant $C=C(d,\ell,\varepsilon)$ such that,
for every sufficiently large $N$,
\[
    \int_{N\ell}^{\infty}e^{-\varepsilon e^s}e^{ds/2}\,\mathrm{d}s
    \leq
    C
    \int_{(N-1)\ell}^{N\ell}
    e^{-(\varepsilon/2)e^s}e^{ds/2}\,\mathrm{d}s.
\]
To verify this, put $Y=e^{N\ell}$ and $\alpha=d/2$. The left-hand side is
\[
    \int_Y^\infty e^{-\varepsilon y}y^{\alpha-1}\,\mathrm{d}y
    \leq e^{-\varepsilon Y/2}
        \int_0^\infty e^{-\varepsilon y/2}y^{\alpha-1}\,\mathrm{d}y.
\]
The integral on the right-hand side of the claimed comparison is at
least
\[
    e^{-\varepsilon Y/2}\int_{e^{-\ell}Y}^Y y^{\alpha-1}\,\mathrm{d}y
    = e^{-\varepsilon Y/2}\frac{1-e^{-\alpha\ell}}{\alpha}Y^\alpha.
\]
Since $Y\geq1$, the comparison follows with a constant depending only
on $d,\ell,\varepsilon$ (in fact for every $N\geq1$).
Consequently,
\[
    |a_{N-1}|
    \int_{N\ell}^{\infty}e^{-\varepsilon e^s}e^{ds/2}\,\mathrm{d}s
    \leq
    C
    \int_{(N-1)\ell}^{N\ell}
    e^{-(\varepsilon/2)e^s}|A(s)|e^{ds/2}\,\mathrm{d}s.
\]
The right-hand side is the $N$-th term of the convergent series associated
with $p_{d,\varepsilon/2}(A)$, and therefore tends to zero.

Combining both tails we obtain
\[
    p_{d,\varepsilon}(A^{(N)}-A)\to0.
\]
Since $\varepsilon>0$ was arbitrary, we conclude that
$A^{(N)}\to A$ in the topology of $\mathscr G_d$.
\end{proof}

\begin{lemma}[Distributional identity for infinite logarithmic blocks]
\label{lem:infinite-block-distributional-identity}
Let $\ell>0$ and let
\[
    A(s)=\sum_{k\in\mathbb Z}a_k\mathbf 1_{[k\ell,(k+1)\ell)}(s)
\]
be a profile that is constant on blocks of step $\ell$ and such that
$A\in\mathscr G_d$. Define its jumps by
\[
    h_k:=a_k-a_{k-1},
    \qquad k\in\mathbb Z.
\]
Then, in $\mathcal D'(\mathbb R)$,
\[
    DA=\sum_{k\in\mathbb Z}h_k\delta_{k\ell}.
\]
Moreover,
\[
    \partial_\tau T_dA
    =
    \sum_{k\in\mathbb Z}h_kK_d(k\ell-\tau)
    \qquad\text{in }\mathcal D'(\mathbb R),
\]
where the series on the right-hand side is understood as the distributional
limit of the truncated sums
\[
    \sum_{k=-N+1}^{N-1}h_kK_d(k\ell-\tau).
\]
\end{lemma}

\begin{proof}
Integrating by parts on the intervals meeting the compact support of
$\varphi\in C_c^\infty(\mathbb R)$ gives
$\langle DA,\varphi\rangle=\sum_k h_k\varphi(k\ell)$, a finite sum.
For the constant-tail truncation $A^{(N)}$ of
Lemma~\ref{lem:saturated-truncations-Gd}, there are no jumps at
$\pm N\ell$, since the exterior levels agree with the adjacent blocks.
Thus
\[
    DA^{(N)}=\sum_{k=-N+1}^{N-1}h_k\delta_{k\ell}.
\]
The bounded variation identity from Proposition~\ref{prop:bv-visible-class}
gives
\[
    \partial_\tau T_dA^{(N)}(\tau)
    =\sum_{k=-N+1}^{N-1}h_kK_d(k\ell-\tau).
\]
Since $A^{(N)}\to A$ in $\mathscr G_d$ and $T_d$ is continuous into
$C^\infty_{\mathrm{loc}}$ by
Lemma~\ref{lem:logarithmic-trace-regularization}, the displayed sums
converge to $\partial_\tau T_dA$ in $\mathcal D'(\mathbb R)$.
\end{proof}

\begin{theorem}[Square-function characterization of fixed-step profiles]
\label{thm:discrete-annular-visibility-threshold}
Let $\ell>0$ and let $(a_k)_{k\in\mathbb Z}$ be a complex sequence. Define
\[
    A(s)
    =
    \sum_{k\in\mathbb Z}
    a_k\mathbf 1_{[k\ell,(k+1)\ell)}(s),
\]
and its discrete jumps
\[
    h_k=a_k-a_{k-1},
    \qquad k\in\mathbb Z.
\]
Then
\[
    A\in\mathscr V_d
    \quad\Longleftrightarrow\quad
    (h_k)_{k\in\mathbb Z}\in\ell^2(\mathbb Z).
\]
In particular, square summability of the jumps already implies
$A\in\mathscr G_d$. When these conditions hold,
\[
    \partial_\tau T_dA(\tau)
    =
    \sum_{k\in\mathbb Z}
    h_k K_d(k\ell-\tau)
\]
with convergence in $L^2(\mathbb R)$, and
\[
    \mathscr E_d(A)^2
    =
    \sum_{j,k\in\mathbb Z}
    h_j\overline{h_k} C_d(\ell(k-j)).
\]
The double series converges absolutely. Moreover, there exist constants
$0<c_{d,\ell}\leq C_{d,\ell}<\infty$ such that
\[
    c_{d,\ell}
    \sum_{k\in\mathbb Z}|h_k|^2
    \leq
    \mathscr E_d(A)^2
    \leq
    C_{d,\ell}
    \sum_{k\in\mathbb Z}|h_k|^2.
\]
The optimal constants are precisely those in
Proposition~\ref{prop:optimal-riesz-bounds}.
\end{theorem}

\begin{proof}
Suppose first that $h\in\ell^2(\mathbb Z)$. Telescoping from $a_0$
and applying Cauchy--Schwarz gives
\[
    |a_k|\leq |a_0|+\sqrt{|k|}\,\|h\|_{\ell^2},\qquad k\in\mathbb Z.
\]
For $s\in[k\ell,(k+1)\ell)$, $|k|\leq1+|s|/\ell$, so
$|A(s)|\lesssim_\ell |a_0|+(1+|s|)^{1/2}\|h\|_{\ell^2}$.
This bound is integrable against every weight in
\eqref{eq:log-gaussian-seminorm}, whence $A\in\mathscr G_d$.

By Lemma~\ref{lem:kernel-discrete-riesz}, the symmetric partial sums
$F_N=\sum_{|k|\leq N}h_kK_d(k\ell-\cdot)$ converge in $L^2$ to a limit
$F$. Lemma~\ref{lem:infinite-block-distributional-identity} identifies
their distributional limit with $\partial_\tau T_dA$, so
$F=\partial_\tau T_dA$ and $A\in\mathscr V_d$. The two-sided estimate
follows by passing to the limit in the Riesz bounds. For the energy
identity, put $c_n=C_d(n\ell)$. The explicit autocorrelation gives
$c_n\lesssim_{d,\ell}e^{-d\ell|n|/2}$, so $c\in\ell^1(\mathbb Z)$.
Young's inequality and Cauchy--Schwarz give
\[
    \sum_{j,k\in\mathbb Z}|h_j||h_k|c_{k-j}
    \leq \|c\|_{\ell^1}\|h\|_{\ell^2}^2<\infty.
\]
The finite Gramian identities for $F_N$ therefore converge absolutely
to the asserted double series for $\mathscr E_d(A)^2=\|F\|_2^2$.

Conversely, if $A\in\mathscr V_d$, then
$\partial_\tau T_dA\in L^2$ and the symmetric sums converge to it in
$\mathcal D'$ by Lemma~\ref{lem:infinite-block-distributional-identity}.
Lemma~\ref{lem:L2-rigidity-Kd-translates} gives $h\in\ell^2$.
Finally, every finitely supported sequence of jumps is realized by
levels obtained by telescoping from $a_0$. The resulting profiles have
finite energy by the sufficient condition. Consequently, the optimal
constants coincide with the optimal Riesz bounds in
Proposition~\ref{prop:optimal-riesz-bounds}.
\end{proof}

\begin{remark}[Prescribed jumps]
\label{rem:discrete-prescribed-visible-energy}
Every complex square-summable jump sequence is realized by a profile
in $\mathscr V_d$ on the prescribed lattice, unique up to an additive
constant. The theorem gives a two-sided estimate for its energy.
\end{remark}

\begin{remark}[Annular formulation]
\label{rem:annular-discrete-threshold}
Taking $\ell=2$, a profile
\[
    A(s)=
    \sum_{k\in\mathbb Z}
    a_k\mathbf 1_{[2k,2k+2)}(s)
\]
corresponds to a datum that is constant on the annuli
\[
    e^k\leq |x|<e^{k+1}.
\]
Therefore
Theorem~\ref{thm:discrete-annular-visibility-threshold} identifies the
criterion for finiteness of the square function:
\[
    A\in\mathscr V_d
    \quad\Longleftrightarrow\quad
    (a_k-a_{k-1})\in\ell^2(\mathbb Z).
\]

This formulation is compatible with the annular constructions of
\cite{RobinsonRodriguezBernal2018}. In particular, the annuli
\[
    \lambda_j\mathcal A(r_j),
    \qquad
    \mathcal A(r_j)=\{y:r_j^{-1}<|y|<r_j\},
\]
are transformed, under $s=\log |x|^2$, into the intervals
\[
    \left(
        2\log\lambda_j-2\log r_j,\,
        2\log\lambda_j+2\log r_j
    \right).
\]
Multiplicative separation of annuli thus becomes separation of blocks on
the logarithmic line. For the fixed logarithmic lattice, the theorem controls the squared
$\ell^2$ norm of the annular jumps.
\end{remark}

\subsection{Inclusions between the function spaces}
\label{subsec:visible-class-inclusions}

The results of Sections~\ref{sec:visible-functional-structure}
and~\ref{sec:annular-blocks-discrete-thresholds} give the following
chain of inclusions:
\[
    BV(\mathbb R)
    \subsetneq
    \mathscr V_d
    \subsetneq
    \mathscr G_d
    \subsetneq
    L^1_{\mathrm{loc}}(\mathbb R).
\]

\begin{remark}[Strictness of the inclusions]
\label{rem:strict-functional-inclusions}
The inclusion $\mathscr V_d\subsetneq\mathscr G_d$ is strict by
Proposition~\ref{prop:gaussian-not-visible-example}: the infinite exterior
staircase belongs to the Gaussian class, but its square-function energy diverges.

The inclusion $\mathscr G_d\subsetneq L^1_{\mathrm{loc}}(\mathbb R)$
is strict by Remark~\ref{rem:not-every-simple-function-in-Gd}: there exist
profiles on logarithmic blocks which are locally integrable but do
not satisfy the Gaussian conditions as $s\to-\infty$.

To see that $BV(\mathbb R)\subsetneq\mathscr V_d$, consider
\[
    A(s)=\sum_{k=1}^{\infty}\frac1k\mathbf 1_{[k\ell,\infty)}(s),
    \qquad \ell>0.
\]
The sum is locally finite and the jump sequence is in $\ell^2$ but not
in $\ell^1$. By Theorem~\ref{thm:discrete-annular-visibility-threshold},
$A\in\mathscr V_d$ (and in particular $A\in\mathscr G_d$). On the other
hand, $|DA|(\mathbb R)=\sum_{k\geq1}k^{-1}=\infty$, so $A\notin BV(\mathbb R)$.
\end{remark}

\begin{proposition}[Density of tails with infinite square-function energy]
\label{prop:density-divergent-visible-energy}
Let $\ell>0$ and set
\[
    B(s)=\sum_{k=1}^{\infty}\mathbf 1_{[k\ell,\infty)}(s).
\]
This is a block profile of step $\ell$ with linear growth toward
$+\infty$, so $B\in\mathscr G_d$. Its jumps equal one for $k\geq1$ and
zero otherwise.

Then, for every $A\in\mathscr G_d$, the profiles
\[
    A_N
    =
    A\mathbf 1_{(-\infty,N\ell)}
    +
    B\mathbf 1_{[N\ell,\infty)}
\]
belong to $\mathscr G_d$ and satisfy
\[
    A_N\to A
\]
in the topology generated by the seminorms $p_{d,\varepsilon}$.

In particular, if $A$ is also a block profile of step $\ell$, then each
$A_N$ is a block profile of step $\ell$ and, for every $N$,
\[
    A_N\in\mathscr G_d\setminus\mathscr V_d.
\]
That is, within the Gaussian subclass of block profiles with fixed step
size, profiles with infinite square-function energy are dense.
\end{proposition}

\begin{proof}
Since $|A_N|\leq|A|+|B|$, each $A_N$ belongs to $\mathscr G_d$.
For every $\varepsilon>0$,
\[
    p_{d,\varepsilon}(A_N-A)
    =\int_{N\ell}^\infty e^{-\varepsilon e^s}|B(s)-A(s)|e^{ds/2}\,\mathrm{d}s
    \longrightarrow0
\]
by integrability of the weighted difference. If $A$ is constant on
blocks of step $\ell$, so is $A_N$. Its jumps equal one for all
sufficiently large indices, so they do not belong to $\ell^2$.
Theorem~\ref{thm:discrete-annular-visibility-threshold} gives
$A_N\notin\mathscr V_d$.
\end{proof}

\begin{remark}[Exterior tail replacement]
Replacing the positive logarithmic tail by a fixed Gaussian-admissible
profile is the radial counterpart of exterior gluing in
\cite[Theorems~6.5 and~6.6]{RobinsonRodriguezBernal2018}. As the cutoff
radius tends to infinity the replacement converges in the Gaussian
topology. In the fixed-step class, choosing a tail whose jumps are not
in $\ell^2$ yields infinite square-function energy.
\end{remark}

\begin{proposition}[Density and generic divergence in the Gaussian class]
\label{prop:generic-divergent-visible-energy}
In the topology of $\mathscr G_d$, both $\mathscr V_d$ and
$\mathscr G_d\setminus\mathscr V_d$ are dense. Moreover, the latter is
residual (a dense $G_\delta$ set), so infinite square-function energy is generic
in the sense of Baire.
\end{proposition}

\begin{proof}
Lemma~\ref{lem:log-gaussian-density} and
Theorem~\ref{thm:temporal-square-gamma} give density of $\mathscr V_d$,
since it contains $C_c^\infty(\mathbb R)$. For $n\geq1$, let
\[
    F_n=\{A\in\mathscr G_d:\mathscr E_d(A)\leq n\}.
\]
If $A_j\to A$ in $\mathscr G_d$, the continuity of the logarithmic trace
in Lemma~\ref{lem:logarithmic-trace-regularization} yields pointwise
convergence of the derivatives. Fatou's lemma gives
$\mathscr E_d(A)^2\leq\liminf_j\mathscr E_d(A_j)^2$. Since
$\mathscr G_d$ is metrizable by Proposition~\ref{prop:Gd-frechet}, each
$F_n$ is closed. By Proposition~\ref{prop:gaussian-not-visible-example},
$\mathscr V_d$ is a proper vector subspace of $\mathscr G_d$. A proper
vector subspace has empty interior: otherwise it contains a neighborhood
of zero and absorbs every vector by scalar multiplication. Thus each
$F_n\subset\mathscr V_d$ has empty interior. Since
$\mathscr V_d=\bigcup_{n\geq1}F_n$, its complement is a countable
intersection of open dense sets. The Baire category theorem applies
because $\mathscr G_d$ is Fr\'echet, proving the assertion.
\end{proof}

\appendix
\section{Topology of the logarithmic classes}
\label{sec:appendix-topology}

We establish completeness of the Gaussian class and of the domain of
its trace derivative, equipped with the graph topology. We use standard
facts on locally convex spaces \cite{Rudin1991}.

For $n\in\mathbb N$ we write
\[
    p_{d,1/n}(A)
    =
    \int_{\mathbb R}
    e^{-e^s/n}|A(s)|e^{ds/2}\,\mathrm{d}s.
\]
The topology of $\mathscr G_d$ will be the locally convex topology generated
by the countable family of seminorms $(p_{d,1/n})_{n\ge1}$.

\begin{proposition}[The logarithmic Gaussian class is Fréchet]
\label{prop:Gd-frechet}
The class $\mathscr G_d$, equipped with the seminorms
$(p_{d,1/n})_{n\ge1}$, is a Fréchet space.
\end{proposition}

\begin{proof}
The countable family of seminorms separates points modulo equality
almost everywhere and defines a metrizable locally convex topology
\cite[Chapter~1]{Rudin1991}. To prove completeness, let $(A_j)$ be
Cauchy for every $p_{d,1/n}$. For each $n$, completeness of
$L^1(e^{-e^s/n}e^{ds/2}\,\mathrm{d}s)$ gives a limit $A^{(n)}$ in that
weighted space. If $m\geq n$, then $p_{d,1/n}\leq p_{d,1/m}$;
thus the limits agree almost everywhere by uniqueness in the space
with weight $e^{-e^s/n}e^{ds/2}$. Denote their common representative
by $A$. For every $n$, $p_{d,1/n}(A)<\infty$ and
$p_{d,1/n}(A_j-A)\to0$. Cofinality of these seminorms in the family
$(p_{d,\varepsilon})_{\varepsilon>0}$ gives $A\in\mathscr G_d$ and
convergence in its topology.
\end{proof}

\begin{definition}[Graph topology]
\label{def:visible-graph-topology}
We equip $\mathscr V_d$ with the graph topology induced by the family of
seminorms
\[
    A\mapsto p_{d,1/n}(A),
    \qquad n\in\mathbb N,
\]
together with the seminorm
\[
    A\mapsto \mathscr E_d(A)
    =
    \|\partial_\tau T_dA\|_{L^2(\mathbb R)}.
\]
\end{definition}

\begin{proposition}[The finite-energy class is Fréchet]
\label{prop:Vd-graph-frechet}
The class $\mathscr V_d$, equipped with the graph topology of
Definition~\ref{def:visible-graph-topology}, is a Fréchet space.
\end{proposition}

\begin{proof}
The graph topology is metrizable and locally convex, since it is
specified by a countable separating family of seminorms
\cite[Chapter~1]{Rudin1991}. Let $(A_j)$ be Cauchy in this topology.
By Proposition~\ref{prop:Gd-frechet} and completeness of $L^2$,
there exist $A\in\mathscr G_d$ and $F\in L^2(\mathbb R)$ such that
\[
    A_j\to A\quad\text{in }\mathscr G_d,
    \qquad \partial_\tau T_dA_j\to F\quad\text{in }L^2(\mathbb R).
\]
By Lemma~\ref{lem:logarithmic-trace-regularization}, the derivatives
also converge to $\partial_\tau T_dA$ in $C^\infty_{\mathrm{loc}}$.
Uniqueness of the distributional limit gives $F=\partial_\tau T_dA$,
so $A\in\mathscr V_d$. Both $p_{d,1/n}(A_j-A)$ and
$\mathscr E_d(A_j-A)=\|\partial_\tau T_dA_j-F\|_2$ tend to zero.
This proves completeness for the graph topology.
\end{proof}

Thus $A\mapsto\partial_\tau T_dA$, with domain $\mathscr V_d$ in
$\mathscr G_d$ and values in $L^2(\mathbb R)$, is a closed operator.

\bibliographystyle{plain}
\bibliography{RR-SF}

\end{document}